\documentclass[12pt]{amsart}

\usepackage[T1]{fontenc}
\usepackage{amsmath,amssymb,amscd}
\usepackage{amsthm,mathtools}
\usepackage{mathrsfs}
\usepackage{newtxtext,newtxmath}
\usepackage{xcolor}
\usepackage[margin=1.0in]{geometry}
\usepackage{microtype}
\usepackage{hyperref}
\hypersetup{colorlinks=true,linkcolor=cyan,citecolor=magenta,urlcolor=magenta}

\numberwithin{equation}{section}

\theoremstyle{plain}
\newtheorem{theorem}{Theorem}[section]
\newtheorem{proposition}[theorem]{Proposition}
\newtheorem{lemma}[theorem]{Lemma}
\newtheorem{corollary}[theorem]{Corollary}

\theoremstyle{definition}

\theoremstyle{remark}

\newcommand{\kk}{\Bbbk}
\newcommand{\Hom}{\operatorname{Hom}}
\newcommand{\End}{\operatorname{End}}
\newcommand{\Der}{\operatorname{Der}}
\newcommand{\Spec}{\operatorname{Spec}}
\newcommand{\rank}{\operatorname{rank}}
\newcommand{\Pois}{\mathrm{Pois}}
\newcommand{\sPois}{\mathsf{Pois}}
\newcommand{\sCom}{\mathsf{Com}}
\newcommand{\sLie}{\mathsf{Lie}}
\newcommand{\sCoLie}{\mathsf{coLie}}
\newcommand{\sLB}{\mathsf{LieBialg}}
\newcommand{\sInc}{\mathsf{Inc}}
\newcommand{\smCYBE}{\mathsf{mCYBE}}
\newcommand{\GL}{\operatorname{GL}}
\newcommand{\Harr}{\mathrm{Harr}}
\newcommand{\Hoch}{\mathrm{Hoch}}
\newcommand{\CE}{\mathrm{CE}}
\newcommand{\LP}{\mathrm{LP}}
\newcommand{\LB}{\mathrm{LB}}
\newcommand{\Sym}{\operatorname{Sym}}
\newcommand{\cO}{\mathcal O}
\newcommand{\cC}{\mathcal C}
\newcommand{\frg}{\mathfrak g}

\title{Rigidity and Incidence of Coupled Quadratic Laws}

\author{Atabey Kaygun}
\address{Istanbul, Turkey}

\begin{document}
\begin{abstract}
  Over an algebraically closed field of characteristic zero, anisotropy of the primary obstruction
  for an equivariant quadratic parameter scheme implies geometric rigidity.
  Without smoothness assumptions, it bounds the generic length of the corresponding component
  by $2^{\dim H^2}$. We identify the first Smith layer along a formal arc with the polarized obstruction.
  For a coupled law over a cohomologically rigid component, all positive Smith exponents
  of the second differential reduce to the compatible fiber.
  Semisimple Poisson laws attain the rigidity bound, whereas semisimple Lie bialgebras
  exhibit nonflat incidence families with explicit root-theoretic torsion multiplicities.
\end{abstract}

\maketitle

\section{Introduction}\label{sec:intro}

A geometrically rigid algebra law need not be cohomologically rigid: its orbit may be open
in the reduced parameter scheme while the scheme itself retains nontrivial infinitesimal
deformations. We consider parameter schemes defined by equivariant homogeneous quadratic identities.
We prove that anisotropy of the primary obstruction on second deformation cohomology
forces geometric rigidity. It also bounds the generic length of the corresponding
irreducible component by $2^{\dim H^2}$. The bound is sharp: semisimple Lie algebras with
zero Poisson multiplication realize equality, with an explicit complete-intersection
transverse structure. In contrast, compatible Lie cobrackets on the same semisimple Lie
algebras form a positive-dimensional quadratic cone. This contrast motivates our study
of rigidity and incidence geometry for coupled quadratic laws.

The obstruction bound comes from a scheme-theoretic inclusion of the tangent cone of a
transverse affine slice into the zero scheme of the primary obstruction. The slice is
obtained by an elementary \'etale action chart, with no smoothness assumption on the
reduced parameter scheme and no reductivity assumption on the stabilizer. When the
obstruction is anisotropic, the transverse local ring is Artinian; a regular sequence
of quadrics then bounds every graded piece of its maximal-ideal filtration. Thus the
criterion controls not just orbit openness but the nilpotent structure along the orbit.

Actual deformation families require a different invariant. The kernel of the universal
linearized relation operator need not commute with base change across rank jumps. Its
bilinear incidence scheme nevertheless represents the fiberwise cocycle functor. Along
an arc over $\kk[[t]]$, local Smith normal form describes this incidence family and
identifies its flatness with the absence of positive invariant-factor valuations. The
first Smith layer is the rank of the polarized primary obstruction against the initial
tangent class. These invariants measure specialization along reduced families, not the
nilpotent directions of a rigid orbit.

Coupling two quadratic laws by a bilinear compatibility identity brings these two
phenomena into a common framework. Over a cohomologically rigid first component, the
open orbit preimage is an associated bundle with fiber the compatible quadratic cone.
The universal coupled Jacobian over this fiber splits, up to invertible row and column
operations, into a unit block, the fiber Jacobian, and zero blocks. Consequently the
positive Smith exponents of any formal arc over the rigid component reduce to those of
its gauge-transformed fiber arc. A separate exact sequence compares coupled deformation
cohomology with the component cohomologies and isolates the first-order compatibility
obstruction.

For Poisson algebras, the compatible multiplications over a nonzero semisimple Lie
algebra $\frg$ are generated by the traceless Jordan products on its simple factors of
type $A_\ell$ with $\ell\ge2$. If there are $r$ such factors, associativity cuts out the
fiber $\Spec\kk[t_1,\ldots,t_r]/(t_1^2,\ldots,t_r^2)$. The corresponding open orbit
thickening has generic length $2^r$, and its transverse Hilbert series is $(1+z)^r$.
This realizes equality in the general rigidity bounds in every filtration degree.
Finite \'etale commutative algebras give the complementary reduced Poisson examples.
For Lie bialgebras over $\frg$, the compatible fiber is instead the modified classical
Yang--Baxter scheme. Its Jacobian determines the coupled Smith profile; in rank at least
two, Cartan bivectors give nonflat incidence families with an explicit multiplicity of
exponent one in terms of the root system. The contrast explains why reduced formal arcs
can detect genuine cobracket deformations but cannot see the nilpotent Poisson fibers.

\subsection{Relation to existing work}\label{subsec:literature}

The classical cohomological rigidity criterion goes back to Gerstenhaber \cite{Gerstenhaber1964},
Nijenhuis--Richardson \cite{NijenhuisRichardson1967}, and Gabriel \cite{Gabriel1975}.
Vanishing of second deformation cohomology makes the orbit a smooth open subscheme.
We record this criterion for equivariant quadratic schemes and describe open orbit
preimages along equivariant projections as associated bundles.

The converse fails: obstructed rigid orbits can support generically nonreduced components,
akin to Mumford's pathology on Hilbert schemes \cite{Mumford1962}.
Richardson \cite{Richardson1967} discovered this phenomenon for Lie algebras.
Gerstenhaber and Schack \cite{GerstenhaberSchack1986} established it for associative
algebras in characteristic zero.
Rim \cite{Rim1972} formalized the primary quadratic squaring obstruction.
Rauch \cite{Rauch1972} and Carles--M\'arquez \cite{CarlesMarquez2011} analyzed obstructions
on Jacobi schemes of Lie algebras.
In \cite[Propositions~3.1 and 3.4, Theorem~3.6]{Kaygun2026}, anisotropy of the primary
obstruction implies geometric rigidity on algebraic moduli stacks, assuming smoothness
of the ambient reduced component.
Our transverse tangent-cone argument removes this hypothesis and yields sharp
generic-length and filtration bounds on affine quadratic parameter schemes.

On the nonrigidity side, bilinear cocycle incidence schemes were introduced for
single-operation algebras in \cite{Kaygun2025}.
Local Smith profiles and exact torsion layers along formal arcs were introduced
for twisted Calabi--Yau algebras in \cite[\S\S2.1, 3.2]{KaygunSmith2026}.
Signed Euler--Smith invariants extend this construction \cite[\S3]{KaygunSignedSmith2026}.
A positive invariant-factor valuation implies orbit non-openness directly by equivariance.
Section~\ref{sec:incidence} characterizes flatness and vertical $t$-torsion of pullback
incidence schemes and identifies the first Smith torsion layer with the rank of the
polarized Rim--Rauch pairing.
Section~\ref{sec:coupled} establishes coupled Jacobian reduction over cohomologically rigid base laws.

Deformations of brackets on a fixed commutative algebra are governed by
Lichnerowicz--Poisson cohomology \cite{Lichnerowicz1977}.
Huebschmann \cite{Huebschmann1990} formulated this theory algebraically via
K\"ahler differentials and Lie--Rinehart algebras (see also \cite{LGPV2013}).
Simultaneous deformations of product and bracket instead involve operadic Poisson cohomology
\cite{Fresse1998,Fresse2006,GinzburgKaledin2004,LodayVallette2012}.
The compatibility of Harrison \cite{Harrison1962} and Chevalley--Eilenberg
\cite{ChevalleyEilenberg1948} cochains is described through the Leibniz distributive law
\cite{FoxMarkl1997} and Leibniz-pair cohomology \cite{FGV1995}.
Markl and Remm \cite{MarklRemm2006} compressed both operations into one binary law defined by
a single quadratic relation, in which Goze--Remm \cite[Remarks~35--36]{GozeRemm2008} and Remm
\cite{Remm2012} studied polarized cocycles and low-dimensional rigidity, while recent
classifications
\cite{AbdelwahabBarreiroCalderonOuaridi2023,AbdelwahabOuaridiMartinGonzalez2025,OuaridiOmirov2025}
determine open orbits, reduced components, and solvable extensions in low dimensions and in
the nilpotent regime. Dually, Lie bialgebras and coboundary classical $r$-matrices were
introduced by Drinfeld \cite{Drinfeld1983} (see also \cite{ChariPressley1994}), with
bicomplex deformation cohomology constructed by Lecomte and Roger \cite{LecomteRoger1990} and
reformulated via the big bracket by Kosmann-Schwarzbach
\cite{KosmannSchwarzbach1992,KosmannSchwarzbach1996}.
We do not introduce new cohomology theories for either structure.
Instead, the exact sequences of Sections~\ref{sec:coupled} and \ref{sec:coupled-examples}
place the Leibniz-pair and Lecomte--Roger comparisons on a common scheme-theoretic footing.
This formulation is compatible with our fiber-bundle and Smith-reduction criteria.

Over a semisimple Lie algebra $\frg$, Kubo \cite{Kubo1996} proved set-theoretically that
every compatible associative product vanishes. The adjoint multiplicity formula in $\Sym^2\frg$ is due to Panyushev and Yakimova
\cite[Theorem~3.3]{PanyushevYakimova2008} (revisited in
\cite[Theorem~1.4]{LeFlochSmilga2024}).
Combining it with Kubo's vanishing, Section~\ref{sec:semisimple} determines the
scheme-theoretic fiber. Traceless Jordan deformations on $A_\ell$ ($\ell\ge2$)
summands survive at first order but are obstructed at second order.
For transposed Poisson structures on $\frg$, by contrast, the relevant
$\frac12$-derivations already vanish at first order \cite{FerreiraKaygorodovLopatkin2021}.
Our calculation yields explicit complete-intersection local rings and generically
nonreduced components of $\sPois(W)$. The component associated with
$\mathfrak{sl}_3$ already has generic length two in dimension eight. Over the same semisimple orbit, combining Drinfeld's
coboundary theorem \cite{Drinfeld1983,ChariPressley1994} with coupled Smith reduction yields
the open modified classical Yang--Baxter bundle in $\sLB(W)$ and explicit polarized
Yang--Baxter torsion multiplicities along coboundary rays.

\subsection{Conventions and notation}\label{subsec:notation}

Throughout, $\kk$ is a field of characteristic zero and $W$ is an $n$-dimensional
$\kk$-vector space. For $p,q\ge1$, set $W^{p,q}=\Hom_\kk(W^{\otimes p},W^{\otimes q})$; thus
$W^{1,1}=\End_\kk(W)=\mathfrak{gl}(W)$, while $\Hom_\kk(\Sym^2W,W)$ and
$\Hom_\kk(\Lambda^2W,W)$ denote symmetric and alternating binary operations inside
$W^{2,1}$. Pointwise and tautological cochain complexes are written $C_x^\bullet$ and
$\cC_Q^\bullet$, with binary operations in degree two.  Algebra laws are not assumed unital
unless stated.

\section{Quadratic parameter schemes and rigidity}\label{sec:quadratic}
\subsection{Tautological complexes and Fitting strata}

Let $G=\GL(W)$, let $\operatorname{Op}(W)$ and $\operatorname{Rel}(W)$ be finite-dimensional
algebraic $G$-representations, and let $Q:\operatorname{Op}(W)\to\operatorname{Rel}(W)$ be a
$G$-equivariant homogeneous quadratic map with symmetric bilinear polarization
$B_Q(u,v)=\tfrac12(Q(u+v)-Q(u)-Q(v))$. Writing $\mathbb A(E)=\Spec\Sym(E^\vee)$ for a
finite-dimensional $\kk$-vector space $E$, let $I_Q$ and $J_Q$ be the ideals generated by
the coordinate forms of $Q$ and $B_Q$. Define the parameter scheme
$X_Q=V(I_Q)\subseteq\mathbb A(\operatorname{Op}(W))$ and the $G$-stable bilinear incidence
scheme $\sInc_Q=V(J_Q)\subseteq\mathbb A(\operatorname{Op}(W)\oplus\operatorname{Op}(W))$,
viewed over $\mathbb A(\operatorname{Op}(W))$ via the first projection $(x,y)\mapsto x$
(with pullback $X_Q$ along the diagonal and restriction
$\sInc_Q|_{X_Q}=\sInc_Q\times_{\mathbb A(\operatorname{Op}(W))}X_Q$). For $x\in X_Q(\kk)$,
define
\begin{align*}
  d_x^1(f)&=-\left.\frac{d}{dt}\right|_{t=0}\bigl((1+tf)\cdot x\bigr),\\
  d_x^2(\varphi)&=Q(x+\varphi)-Q(x)-Q(\varphi)=2B_Q(x,\varphi),
\end{align*}
and let $\boldsymbol x\in\cO_{X_Q}\otimes\operatorname{Op}(W)$ be the tautological section,
inducing $G$-equivariant morphisms on $X_Q$:
\begin{equation}\label{eq:Q-universal}
  \cC_Q^1=\cO_{X_Q}\otimes\mathfrak{gl}(W)
  \xrightarrow{d_{\boldsymbol x}^1}
  \cC_Q^2=\cO_{X_Q}\otimes\operatorname{Op}(W)
  \xrightarrow{d_{\boldsymbol x}^2}
  \cC_Q^3=\cO_{X_Q}\otimes\operatorname{Rel}(W).
\end{equation}
Since $\operatorname{char}\kk=0$, for each $x\in X_Q(\kk)$ the stabilizer $G_x\subseteq G$
is smooth with Lie algebra $\frg_x=\ker d_x^1$, and the orbit map $G\to X_Q$ factors through
a smooth locally closed orbit subscheme
$\mathscr O_x:=G/G_x\xrightarrow{\sim}G\cdot x\hookrightarrow X_Q$
\cite[Theorem~3.23, Proposition~7.12, and Theorem~7.18]{Milne2017}.

\begin{proposition}\label{prop:Q-complex}
  The sequence \eqref{eq:Q-universal} is a complex of $\cO_{X_Q}$-modules.  For each
  $x\in X_Q(\kk)$, its fiber
  $C_x^\bullet:\mathfrak{gl}(W)\xrightarrow{d_x^1}\operatorname{Op}(W)\xrightarrow{d_x^2}\operatorname{Rel}(W)$
  satisfies
  \begin{align}\label{eq:Q-tangent}
    \ker d_x^2&=T_x X_Q,&
    (\sInc_Q)_x&\cong\mathbb A(\ker d_x^2),&
    \operatorname{im}d_x^1&=T_x(G\cdot x).
  \end{align}
\end{proposition}
\begin{proof}
  Set $R_Q=\Gamma(X_Q,\cO_{X_Q})$. For $f\in\mathfrak{gl}(W)\otimes R_Q$ and
  $g=1+\varepsilon f\in G(R_Q[\varepsilon]/(\varepsilon^2))$, expanding
  $0=g\cdot Q(\boldsymbol x)=Q(g\cdot\boldsymbol x)=Q(\boldsymbol x-\varepsilon
  d_{\boldsymbol x}^1f)$ gives $-\varepsilon d_{\boldsymbol x}^2(d_{\boldsymbol x}^1f)=0$,
  so $d_{\boldsymbol x}^2d_{\boldsymbol x}^1=0$ on $X_Q$. In \eqref{eq:Q-tangent}, the first
  two identities follow from the linear equation $d_x^2\varphi=2B_Q(x,\varphi)=0$, and the third from smoothness of the
  $G_x$-torsor $G\to G/G_x\cong G\cdot x$.
\end{proof}

Because $\ker d_{\boldsymbol x}^2$ need not commute with base change across rank jumps,
$\sInc_Q|_{X_Q}\to X_Q$ globalizes the cocycle spaces as a scheme family, whereas the
cohomology of the restricted complex is locally free along constant-rank strata.

\begin{proposition}\label{prop:rank}
  The determinantal loci $i_{r_1,r_2}:S_{r_1,r_2}\hookrightarrow X_Q$ where
  $d_{\boldsymbol x}^1$ and $d_{\boldsymbol x}^2$ have Fitting ranks $r_1$ and $r_2$ form a
  finite $G$-invariant locally closed stratification such that
  $\mathcal H^2(i_{r_1,r_2}^*\cC_Q^\bullet)$ is locally free of rank
  $\dim\operatorname{Op}(W)-r_1-r_2$ and its formation commutes with arbitrary base change
  over $S_{r_1,r_2}$.
\end{proposition}
\begin{proof}
  On $S_{r_1,r_2}$, the $(r_i+1)\times(r_i+1)$ minors of $i_{r_1,r_2}^*d_{\boldsymbol x}^i$
  vanish scheme-theoretically and the $r_i\times r_i$ minors generate the unit ideal,
  representing the locus where $\operatorname{coker}(i_{r_1,r_2}^*d_{\boldsymbol x}^i)$ is
  locally free of rank $\rank\cC_Q^{i+1}-r_i$
  (\href{https://stacks.math.columbia.edu/tag/05P8}{Stacks Project, Tag~05P8}).  Local
  splittings make
  $\operatorname{im}(i_{r_1,r_2}^*d_{\boldsymbol x}^1)\subseteq\ker(i_{r_1,r_2}^*d_{\boldsymbol x}^2)\subseteq i_{r_1,r_2}^*\cC_Q^2$
  locally direct summands, so $\mathcal H^2(i_{r_1,r_2}^*\cC_Q^\bullet)$ is locally free of
  rank $\dim\operatorname{Op}(W)-r_1-r_2$ and commutes with base change over $S_{r_1,r_2}$,
  and $G$-equivariance makes each $S_{r_1,r_2}$ $G$-stable.
\end{proof}

By the same Fitting-ideal criterion, on any reduced scheme a morphism of finite locally free
sheaves of locally constant fiberwise rank has locally free kernel, image, and cokernel, and
on $X_Q$ the function
$x\mapsto\dim_{k(x)}H^2(\cC_Q^\bullet\otimes_{\cO_{X_Q}}k(x))=\dim\operatorname{Op}(W)-\rank d_x^1-\rank d_x^2$
is upper semicontinuous, where $k(x)$ denotes the residue field of $x$.

\subsection{Orbit openness, thickenings, and quadratic obstructions}

For any smooth algebraic group $H$ acting on a finite-type $\kk$-scheme $X$ and
$x\in X(\kk)$, write $H\cdot x\subseteq|X|$ for the locally closed topological image of the
orbit map $H\to X$ \cite[Proposition~1.65]{Milne2017}. A point $x\in X_Q(\kk)$ is
\emph{geometrically rigid} if $G\cdot x$ is Zariski open in $|X_Q|$ (equivalently, if
$G/G_x$ is open in $(X_Q)_{\mathrm{red}}$), and \emph{cohomologically rigid} if
$H^2(C_x^\bullet)=0$.

\begin{proposition}\label{prop:rigidity}
  For $x\in X_Q(\kk)$, one has $H^2(C_x^\bullet)=0$ if and only if the orbit immersion
  $G/G_x\hookrightarrow X_Q$ is an open immersion of schemes. In particular,
  $H^2(C_x^\bullet)=0$ implies geometric rigidity.
\end{proposition}
\begin{proof}
  Openness of $G/G_x\hookrightarrow X_Q$ implies $T_x(G/G_x)=T_x X_Q$, hence
  $H^2(C_x^\bullet)=0$ by Proposition~\ref{prop:Q-complex}. Conversely, if
  $H^2(C_x^\bullet)=0$, then
  $\dim\cO_{G/G_x,x}\le\dim\cO_{X_Q,x}\le\dim_\kk T_x X_Q=\dim\cO_{G/G_x,x}$, so
  $\cO_{X_Q,x}$ is a regular local domain of the same Krull dimension as its quotient
  $\cO_{G/G_x,x}$, forcing $\cO_{X_Q,x}\xrightarrow{\sim}\cO_{G/G_x,x}$.  Because $G/G_x$ is
  locally closed in the Noetherian scheme $X_Q$, its defining ideal sheaf vanishes on an
  open neighborhood of $x$; translating over $\overline{\kk}$ and descending makes
  $G/G_x\hookrightarrow X_Q$ an open immersion (compare Voigt's lemma
  \cite[\S1]{Gabriel1975}).
\end{proof}

When an affine parameter scheme projects $G$-equivariantly onto another, pulling back a
smooth open orbit produces an open associated-bundle preimage.

\begin{proposition}\label{prop:orbit-bundle}
  Let $\pi:X\to Y$ be a $G$-equivariant morphism of affine finite-type $\kk$-schemes, let
  $y\in Y(\kk)$ have open orbit subscheme $\mathscr O_y=G/G_y$ in $Y$, and set
  $F=\pi^{-1}(y)$. Then $\pi^{-1}(\mathscr O_y)$ is an open $G$-invariant subscheme of $X$,
  $G$-equivariantly isomorphic to $G\mathbin{\times^{G_y}}F$.
\end{proposition}
\begin{proof}
  Openness and $G$-invariance of $\pi^{-1}(\mathscr O_y)$ follow from continuity and
  equivariance of $\pi$. Pulling back along the smooth $G_y$-torsor
  $G\to G/G_y\cong\mathscr O_y$ \cite[Theorem~3.23, Proposition~7.12, and
  Theorem~7.18]{Milne2017} identifies
  $G\times_{\mathscr O_y}\pi^{-1}(\mathscr O_y)\cong G\times F$ via
  $(g,z)\mapsto(g,g^{-1}\cdot z)$; since $F$ is affine, faithfully flat descent yields
  $\pi^{-1}(\mathscr O_y)\cong G\mathbin{\times^{G_y}}F$.
\end{proof}

For an irreducible component $Z\subseteq|X|$ with generic point $\xi$, we call
$\operatorname{length}_{\cO_{X,\xi}}(\cO_{X,\xi})$ its \emph{generic length} in $X$.

\begin{corollary}\label{cor:orbit-thickening}
  In Proposition~\ref{prop:orbit-bundle}, if $F$ is a finite local $\kk$-scheme of
  $\kk$-dimension $d$ admitting a $G_y$-fixed point $x\in F(\kk)$, then
  $(\pi^{-1}(\mathscr O_y))_{\mathrm{red}}=G\cdot x\cong G/G_y$ and the closure of
  $|\pi^{-1}(\mathscr O_y)|$ in $|X|$ is an irreducible component of dimension
  $\dim G-\dim G_y$ and generic length $d$.
\end{corollary}
\begin{proof}
  Write $F=\Spec A_0$. By Proposition~\ref{prop:orbit-bundle},
  $\pi:\pi^{-1}(\mathscr O_y)\to\mathscr O_y$ is finite locally free of rank $d$, $G_x=G_y$,
  and $gG_y\mapsto g\cdot x$ defines a section
  $s_x:\mathscr O_y\hookrightarrow\pi^{-1}(\mathscr O_y)$ of $\pi$. The maximal ideal of $x$
  in $A_0$ is nilpotent, so descent shows that the ideal sheaf of $s_x(\mathscr O_y)$ in
  $\pi^{-1}(\mathscr O_y)$ is locally nilpotent while $\mathscr O_y\cong G/G_y$ is smooth
  and irreducible of dimension $\dim G-\dim G_y$ (as $G$ is connected). Thus
  $G\cdot x\cong G/G_y$ is the underlying reduced scheme, and the fiber of $\pi$ over the
  generic point $\Spec K$ of $\mathscr O_y$ is a local Artinian $K$-algebra with residue
  field $K$ (split by $s_x$) and $K$-dimension---hence length---$d$.
\end{proof}

When $H^2(C_x^\bullet)\ne0$, second-order obstructions to lifting tangent vectors are
governed by the Rim--Rauch quadratic map induced by $Q$ and $B_Q$ \cite{Rim1972,Rauch1972}.

\begin{proposition}\label{prop:obstruct}
  For $x\in X_Q(\kk)$, the assignment
  $\kappa_x:H^2(C_x^\bullet)\to\operatorname{coker}d_x^2$, $[\varphi]\mapsto[Q(\varphi)]$,
  is a well-defined homogeneous quadratic map with symmetric bilinear polarization
  $\beta_x:H^2(C_x^\bullet)\times H^2(C_x^\bullet)\to\operatorname{coker}d_x^2$ given by
  $\beta_x([\varphi],[\psi])=[B_Q(\varphi,\psi)]$. A tangent vector $\varphi\in\ker d_x^2$
  lifts to $X_Q(\kk[t]/(t^3))$ if and only if $\kappa_x([\varphi])=0$.
\end{proposition}
\begin{proof}
  For $\varphi\in\ker d_x^2$ and $\psi\in\operatorname{Op}(W)$,
  $Q(x+t\varphi+t^2\psi)\equiv t^2(d_x^2\psi+Q(\varphi))\pmod{t^3}$, proving the lifting
  claim. For $g_t=1+tf$ and $\delta f=-d_x^1f$, writing
  $g_t\cdot(x+t\varphi)\equiv x+t(\varphi+\delta f)+t^2\chi\pmod{t^3}$ and comparing
  $t^2$-coefficients in $Q(g_t\cdot(x+t\varphi))=g_t\cdot Q(x+t\varphi)$ gives
  $Q(\varphi+\delta f)-Q(\varphi)=-d_x^2\chi$, so $\kappa_x$ and $\beta_x$ descend to
  $H^2(C_x^\bullet)=\ker d_x^2/\operatorname{im}d_x^1$.
\end{proof}

Write $V(\kappa_x)\subseteq\mathbb A(H^2(C_x^\bullet))$ for the closed subscheme cut out by
the homogeneous coordinate quadrics $\lambda\circ\kappa_x$ with
$\lambda\in(\operatorname{coker}d_x^2)^\vee$. Setting
$(I_Q)_2=\operatorname{im}(Q^*:\operatorname{Rel}(W)^\vee\to\Sym^2(\operatorname{Op}(W)^\vee))$
for the space of quadratic defining forms, $Q$ factors $G$-equivariantly through a minimal
relation space as $\operatorname{Op}(W)\xrightarrow{Q_{\min}}(I_Q)_2^\vee\hookrightarrow\operatorname{Rel}(W)$
via a split injection. While $\operatorname{coker}d_x^2\cong\operatorname{coker}d_x^{2,\min}\oplus K$
depends on redundant relation coordinates $K$, both $\kappa_x$ and $\beta_x$ take values in
the minimal summand $\operatorname{coker}d_x^{2,\min}$, so $X_Q$, $\sInc_Q$,
$H^2(C_x^\bullet)$, $V(\kappa_x)$, and $\rank_\kk\beta_x([\varphi],-)$ depend only on
$(I_Q)_2$. When $\kappa_x$ has trivial zero cone, a transverse slice provides a quantitative
version of geometric rigidity. For a finite local algebra $A$ with maximal ideal
$\mathfrak m$, we use the convention that the nilpotency index is the least positive
integer $a$ with $\mathfrak m^a=0$.

\begin{lemma}\label{lem:transverse-cone}
  For $x\in X_Q(\kk)$, let $N$ complement $\operatorname{im}d_x^1$ in $\operatorname{Op}(W)$,
  and put $S=X_Q\cap(x+N)$. The action gives an \'etale chart from a neighborhood of $(1,x)$
  in $B\times S$ to $X_Q$, where $B$ is a smooth locally closed neighborhood of $1$
  in $G$ of dimension $\dim G/G_x$. Under $T_xS\cong H^2(C_x^\bullet)$, there is a
  closed immersion of tangent cones $C_xS\hookrightarrow V(\kappa_x)$.
\end{lemma}
\begin{proof}
  Choose a linear complement $H_0$ of $\frg_x$ in $\mathfrak{gl}(W)$
  and put $B=(1+H_0)\cap G$. The ambient action morphism
  $B\times(x+N)\to\mathbb A(\operatorname{Op}(W))$ has differential
  $(-d_x^1|_{H_0})+\operatorname{id}_N$ at $(1,x)$, an isomorphism between
  tangent spaces of smooth schemes of equal dimension. It is therefore \'etale near
  $(1,x)$ (\href{https://stacks.math.columbia.edu/tag/02GU}{Stacks Project, Tag~02GU}).
  Its pullback of $X_Q$ is $B\times S$ by equivariance.

  In coordinates $v\in N$, the slice equations are $d_x^2v+Q(v)=0$. Their linear
  initial forms cut out $V=N\cap\ker d_x^2\cong H^2(C_x^\bullet)$. For each
  $\lambda\in(\operatorname{coker}d_x^2)^\vee$, the equation obtained by applying
  $\lambda$ is the homogeneous quadric $\lambda Q(v)$. Its restriction to $V$ is
  the corresponding coordinate of $\kappa_x$. The ideal defining the tangent cone
  thus contains the linear equations of $V$ and all these quadrics, giving the
  claimed immersion.
\end{proof}

\begin{theorem}[Quantitative quadratic rigidity]\label{thm:quadratic-rigidity}
  Suppose $\kk$ is algebraically closed, $x\in X_Q(\kk)$, and $V(\kappa_x)(\kk)=\{0\}$. Put
  $h=\dim H^2(C_x^\bullet)$. Then $G\cdot x$ is open in $|X_Q|$ and its closure is
  an irreducible component of generic length at most $2^h$. For the transverse
  local ring $(A,\mathfrak m)=(\cO_{S,x},\mathfrak m_x)$ of
  Lemma~\ref{lem:transverse-cone}, one has
  $\dim_\kk\mathfrak m^j/\mathfrak m^{j+1}\le\binom hj$ for all $j\ge0$ and
  $\mathfrak m^{h+1}=0$.
\end{theorem}
\begin{proof}
  Write $V=H^2(C_x^\bullet)$ and let $J$ be the ideal in $P=\Sym(V^\vee)$ generated
  by the coordinates of $\kappa_x$; by Lemma~\ref{lem:transverse-cone},
  $P/J\twoheadrightarrow\operatorname{gr}_{\mathfrak m}A$. When $h=0$, $P=\kk$ gives
  $\mathfrak m/\mathfrak m^2=0$, so $\mathfrak m=0$ by Nakayama's lemma and $A=\kk$. When
  $h\ge1$, $V(\kappa_x)(\kk)=\{0\}$ and the Nullstellensatz give $\sqrt{J}=P_+$. Over the
  infinite field $\kk$, choose $h$ quadrics $q_1,\ldots,q_h$ in $J_2$ forming a homogeneous
  system of parameters by selecting each quadric outside the finitely many
  positive-dimensional minimal primes of the preceding quotient, none of which can contain
  $J_2$. Since $P$ is Cohen--Macaulay, $q_1,\ldots,q_h$ form a regular sequence whose
  quotient has Hilbert series $(1+z)^h$. For every $h\ge0$, the graded surjection
  $P/(q_1,\ldots,q_h)\twoheadrightarrow\operatorname{gr}_{\mathfrak m}A$ (with the empty
  sequence when $h=0$) yields $\dim_\kk\mathfrak m^j/\mathfrak m^{j+1}\le\binom hj$ for all
  $j\ge0$. At $j=h+1$ this gives $\mathfrak m^{h+1}=\mathfrak m^{h+2}$, so Nakayama's lemma
  forces $\mathfrak m^{h+1}=0$, making $A$ Artinian of length
  $\sum_{j=0}^h\dim_\kk\mathfrak m^j/\mathfrak m^{j+1}\le2^h$.

  Shrink $S$ about $x$ to the open subscheme $\Spec A$ supported at $x$, and shrink $B$
  about $1$ so that the \'etale chart $B\times\Spec A\to X_Q$ of
  Lemma~\ref{lem:transverse-cone} is \'etale everywhere; its image in $X_Q$ is then open
  and supported on the orbit. Translating gives orbit openness; irreducibility of
  $G$ then makes the orbit closure an irreducible component. At the generic point
  of $B\times\Spec A$, the local ring is $A\otimes_\kk\kk(B)$, of length
  $\operatorname{length}A$. The generic point maps to the generic point of the
  orbit closure. The induced local homomorphism is flat with a field as closed
  fiber, since the chart is \'etale. Tensoring a composition series shows that
  the two local rings have equal length. This proves the generic-length bound.
\end{proof}

\begin{corollary}\label{cor:rigidity-equality}
  Under the hypotheses of Theorem~\ref{thm:quadratic-rigidity}, the generic length is
  $2^h$ if and only if $C_xS=V(\kappa_x)$ scheme-theoretically and $V(\kappa_x)$ is a
  quadratic complete intersection in $\mathbb A(H^2(C_x^\bullet))$. In this case $A$ is an
  Artinian complete intersection, hence Gorenstein.
\end{corollary}
\begin{proof}
  With the notation of the theorem, the surjections
  $P/(q_1,\ldots,q_h)\twoheadrightarrow P/J\twoheadrightarrow\operatorname{gr}_{\mathfrak m}A$
  are isomorphisms precisely when the last algebra has length $2^h$.
  Conversely, a quadratic complete intersection in $h$ variables supported at the origin
  has length $2^h$. To see the assertion about $A$, choose lifts of a basis of
  $\mathfrak m/\mathfrak m^2$ and a resulting surjection
  $\widehat P=\kk[[u_1,\ldots,u_h]]\twoheadrightarrow A$ with kernel $I$.
  Its initial ideal for the maximal-ideal filtration is generated by the regular
  sequence $q_1,\ldots,q_h$. Choose $f_i\in I$ with initial form $q_i$.
  Successively subtracting combinations of the $f_i$ to raise the order of any
  element of $I$, and using completeness of $\widehat P$, shows that $I=(f_1,\ldots,f_h)$.
  Since $\widehat P/I$ is Artinian, these $h$ elements form a system of parameters in the
  regular local ring $\widehat P$, hence a regular sequence.
\end{proof}

Anisotropy of $\kappa_x$ is sufficient for geometric rigidity, but not necessary.
For $W=\kk$ ($G=\mathbb G_m$), take $\operatorname{Op}(W)=W^{\oplus4}$,
$\operatorname{Rel}(W)=(W^{\otimes2})^{\oplus4}$ and
$Q(z,u,v,w)=(zw-u^2,w^2,v^2,uv)$. At $x=(1,0,0,0)$ the orbit is open in the
reduced $z$-axis, while the slice $z=1$ has coordinate ring
$\kk[u,v]/(u^4,v^2,uv)$. On $H^2(C_x^\bullet)\cong\kk^2$ the obstruction is
$\kappa_x(a,b)=(0,b^2,ab)$ in the three remaining relation coordinates.
Thus $\kappa_x(1,0)=0$ and $\beta_x((1,0),(0,1))\ne0$, but the direction $(1,0)$
is obstructed at fourth order and cannot be the derivative of a formal arc over
$\kk[[t]]$. In particular, vanishing of the primary obstruction together with
nonzero polarized obstruction rank does not imply geometric nonrigidity.

\section{Incidence schemes and Smith profiles}\label{sec:incidence}

When unobstructed formal arcs exist, specialization rank drops of equivariant bundle
morphisms detect nonrigidity. Let a smooth algebraic group $H$ act on a finite-type $\kk$-scheme $X$, and let
$u:\mathcal E\to\mathcal F$ be an $H$-equivariant morphism of finite-rank vector bundles on $X$.
For a formal arc $\gamma:\Spec R\to X$, where $R=\kk[[t]]$, consider the induced $R$-linear map $u_\gamma$.
Its \emph{local Smith exponents} are the valuations $e_i\ge0$ of its nonzero invariant factors $t^{e_i}$.

\begin{proposition}[Equivariant Smith nonrigidity criterion]\label{thm:smith-general}
  Let $x=\gamma(0)$. If $u_\gamma$ has a positive local Smith exponent, then $H\cdot x$ is
  not open in $|X|$.
\end{proposition}
\begin{proof}
  Were $H\cdot x$ open, $\gamma^{-1}(H\cdot x)$ would be an open subset of $\Spec R$
  containing the closed point, hence all of $\Spec R$. The generic and special fibers of
  $u_\gamma$ would then lie over geometric points of the same orbit, forcing equal ranks by
  equivariance, whereas a positive Smith exponent gives
  $\rank_{\kk((t))}u_\gamma>\rank_\kk(u_\gamma\otimes_R\kk)$.
\end{proof}

On $X_Q$, both differentials of \eqref{eq:Q-universal} are $G$-equivariant.  For a formal
arc $\gamma:\Spec R\to X_Q$ ($R=\kk[[t]]$) with $\gamma(t)=x+t\varphi+O(t^2)$, let
$T_\gamma$ be the torsion submodule of $\operatorname{coker}d_\gamma^2$, let
$\Delta_1(T_\gamma)=T_\gamma[t]/t(T_\gamma[t^2])$ be its first
exact local Smith layer \cite[\S3.2]{KaygunSmith2026}, and let $s_1(d_\gamma^2)$ be the
multiplicity of $1$ among the local Smith exponents of $d_\gamma^2$.

\begin{proposition}\label{prop:inc-arc}
  Let $\gamma:\Spec R\to X_Q$ be a formal arc with $x=\gamma(0)$, $r_0=\rank_\kk d_x^2$, and
  positive local Smith exponents $e_1,\ldots,e_s$ for $d_\gamma^2$. Then
  $\sInc_Q|_\gamma=(\sInc_Q|_{X_Q})\times_{X_Q}\Spec R$ has coordinate ring isomorphic to
  $R[y_1,\ldots,y_N]/(y_1,\ldots,y_{r_0},t^{e_1}y_{r_0+1},\ldots,t^{e_s}y_{r_0+s})$, where
  $N=\dim\operatorname{Op}(W)$. In particular, $\sInc_Q|_\gamma\to\Spec R$ is flat if and
  only if $d_\gamma^2$ has no positive local Smith exponents.
\end{proposition}
\begin{proof}
  Since $\sInc_Q|_\gamma$ is cut out inside $\mathbb A(\operatorname{Op}(W))_R$ by the
  linear system $d_\gamma^2y=0$, placing $d_\gamma^2$ in Smith normal form over $R$ yields
  the stated coordinate ring, which is torsion-free (hence flat over the discrete valuation
  ring $R$) if and only if $s=0$.
\end{proof}

Combining the standard first-order perturbation (or Bockstein) rank identity for
$L_0+tL_1+O(t^2)$ with $G$-equivariance of $Q$ identifies the first Smith layer on $X_Q$
with the polarized Rim--Rauch pairing.

\begin{theorem}[Polarized obstruction and first Smith layer]\label{thm:smith-bridge}
  Along any formal arc $\gamma(t)=x+t\varphi+O(t^2)$ in $X_Q$, one has
  $\varphi\in\ker d_x^2$, $\kappa_x([\varphi])=0$, and
  \begin{equation}\label{eq:smith-bridge}
    s_1(d_\gamma^2)=\dim_\kk\Delta_1(T_\gamma)=\rank_\kk\beta_x([\varphi],-).
  \end{equation}
\end{theorem}
\begin{proof}
  Expanding $Q(\gamma(t))=0$ to order $t^2$ yields $d_x^2\varphi=0$ and
  $\kappa_x([\varphi])=0$. Write $L(t):=d_\gamma^2=L_0+tL_1+O(t^2)$, where $L_0=d_x^2$ and
  $L_1=2B_Q(\varphi,-)$. Choose $U(t)=U_0+tU_1+O(t^2)\in\GL(\operatorname{Rel}(W)\otimes R)$
  and $V(t)=V_0+tV_1+O(t^2)\in\GL(\operatorname{Op}(W)\otimes R)$ placing $L(t)$ in Smith
  normal form
  \[
    U(t)L(t)V(t)=\operatorname{diag}(\underbrace{1,\ldots,1}_{r_0},\underbrace{t,\ldots,t}_{s_1},t^{e'_1},\ldots,t^{e'_q},0,\ldots,0)
  \]
  with $e'_j\ge2$. Then
  $T_\gamma\cong(R/(t))^{s_1}\oplus\bigoplus_{j=1}^q R/(t^{e'_j})$, and
  $(R/(t^e))[t]=t((R/(t^e))[t^2])$ for $e\ge2$ gives
  $\dim_\kk\Delta_1(T_\gamma)=s_1$. Modulo $t$,
  $U_0L_0V_0=\operatorname{diag}(I_{r_0},0)$ identifies $V_0^{-1}(\ker L_0)$ with the last
  $N-r_0$ columns and $U_0(\operatorname{im}L_0)$ with the first $r_0$ rows. At order $t$,
  \[
    U_0L_1V_0+U_1L_0V_0+U_0L_0V_1=\operatorname{diag}(0_{r_0},I_{s_1},0).
  \]
  Restricting to $V_0^{-1}(\ker L_0)$ kills $U_1L_0V_0$, and projecting modulo
  $U_0(\operatorname{im}L_0)$ kills $U_0L_0V_1$, so the induced map
  $\overline{L}_1:\ker d_x^2\to\operatorname{coker}d_x^2$ has rank $s_1$.  By
  Proposition~\ref{prop:obstruct}, $\overline{L}_1$ vanishes on $\operatorname{im}d_x^1$ and
  factors as $2\beta_x([\varphi],-)$ on $H^2(C_x^\bullet)$, proving \eqref{eq:smith-bridge}.
\end{proof}

In particular, the positive local Smith exponents of $d_\gamma^2$ are independent of
redundant relation coordinates. Suppose $\beta_x([\varphi],-)\ne0$.
By Propositions~\ref{thm:smith-general} and \ref{prop:inc-arc} and
Theorem~\ref{thm:smith-bridge}, $\sInc_Q|_\gamma$ is not flat over $R$ and
$G\cdot x$ is not open in $|X_Q|$.
Higher exponents $e'_j\ge2$, however, depend on higher jets of $\gamma$,
as illustrated by reparametrization $t\mapsto t^m$.

\section{Coupled quadratic systems}\label{sec:coupled}
\subsection{Compatible fibers and Jacobian reduction}

We now specialize to a \emph{coupled quadratic parameter scheme}: let
$\operatorname{Op}(W)=\operatorname{Op}_1(W)\oplus\operatorname{Op}_2(W)$ and
$\operatorname{Rel}(W)=\operatorname{Rel}_1(W)\oplus\operatorname{Rel}_2(W)\oplus\operatorname{Rel}_{12}(W)$
be finite-dimensional $G$-representations, let
$Q_i:\operatorname{Op}_i(W)\to\operatorname{Rel}_i(W)$ ($i=1,2$) be $G$-equivariant
homogeneous quadratic maps, and let
$M:\operatorname{Op}_1(W)\times\operatorname{Op}_2(W)\to\operatorname{Rel}_{12}(W)$ be a
$G$-equivariant bilinear compatibility map. Setting
$Q(x_1,x_2)=(Q_1(x_1),Q_2(x_2),M(x_1,x_2))$ defines a $G$-equivariant homogeneous quadratic
map whose zero scheme $X_Q\subseteq X_{Q_1}\times X_{Q_2}$ carries diagonal $G$-equivariant
projections $\pi_i:X_Q\to X_{Q_i}$ ($i=1,2$).

For $x_1\in X_{Q_1}(\kk)$, fixing $x_1$ over any commutative $\kk$-algebra makes
$M(x_1,x_2)=0$ linear in $x_2$, so the scheme-theoretic fiber $\pi_1^{-1}(x_1)$ is the
$Q_2$-zero scheme inside $\ker M(x_1,-)$ (and dually for $\pi_2^{-1}(x_2)$).

\begin{proposition}\label{prop:coupled-fibers}
  If $x_1\in X_{Q_1}(\kk)$ satisfies $H^2(C_{x_1}^\bullet)=0$, then at
  $x=(x_1,0)\in X_Q(\kk)$ one has $H^2(C_x^\bullet)\cong\ker M(x_1,-)$, and the Rim--Rauch
  obstruction $\kappa_x$ is induced by $Q_2|_{\ker M(x_1,-)}$.
\end{proposition}
\begin{proof}
  At $x=(x_1,0)$, $d_x^1f=(d_{x_1}^1f,0)$ and
  $d_x^2(\alpha,\beta)=(d_{x_1}^2\alpha,0,M(x_1,\beta))$, so
  $H^2(C_x^\bullet)\cong H^2(C_{x_1}^\bullet)\oplus\ker M(x_1,-)=\ker M(x_1,-)$, and
  $Q(0,\beta)=(0,Q_2(\beta),0)$ identifies $\kappa_x$ with $[Q_2|_{\ker M(x_1,-)}]$.
\end{proof}

Cohomological rigidity of $x_1$ also trivializes the base projection of any formal arc over
$\mathscr O_{x_1}$ and reduces all positive local Smith exponents of the coupled
differential $d^2$ to the fixed fiber $\pi_1^{-1}(x_1)$.

\begin{theorem}[Coupled Jacobian reduction]\label{thm:coupled-jacobian}
  Suppose $x_1\in X_{Q_1}(\kk)$ satisfies $H^2(C_{x_1}^\bullet)=0$. Set $F=\pi_1^{-1}(x_1)$,
  $K=\ker M(x_1,-)$ and $b=\dim\ker d_{x_1}^2$. Over $F$, the universal coupled
  Jacobian is equivalent over $\cO_F$ by elementary block row and column operations to
  $I_{\rank d_{x_1}^2+\rank M(x_1,-)}\oplus d_{\boldsymbol y}^2|_{\cO_F\otimes K}\oplus0$.
  In particular, over $F$ there is an isomorphism
  $\sInc_Q|_F\cong\mathbb A^b\times\sInc_{Q_2|_K}|_F$.
\end{theorem}
\begin{proof}
  Work over $\Gamma(F,\cO_F)$ with tautological second component $\boldsymbol y$, and put
  $A=d_{x_1}^2$, $B=M(-,\boldsymbol y)$, $C=M(x_1,-)$, and $D=d_{\boldsymbol y}^2$.
  The coupled Jacobian, with the compatibility row placed second, has block form
  \[
    \begin{pmatrix}A&0\\ B&C\\0&D\end{pmatrix}.
  \]
  Choose a complement to $\ker A$ and use the split injection on that complement
  to clear the corresponding columns of $B$. Since $\ker A=\operatorname{im}d_{x_1}^1$,
  choose a linear section $\sigma$ of $d_{x_1}^1$ over $\ker A$. The complex identities
  of Proposition~\ref{prop:Q-complex} give $Cd_{\boldsymbol y}^1\sigma=-B|_{\ker A}$
  and $Dd_{\boldsymbol y}^1\sigma=0$. The column operation
  $(\alpha,\beta)\mapsto(\alpha,\beta+d_{\boldsymbol y}^1\sigma(\alpha))$ on
  $\ker A\oplus\operatorname{Op}_2(W)$ eliminates the remaining mixed columns.
  A complement to $K$ then splits off the unit block of $C$, clearing the associated
  columns of $D$. This proves the matrix equivalence over $F$, hence after arbitrary
  base change. The zero columns coming from $\ker A$ supply $b$ unconstrained
  incidence coordinates; the remaining equations are precisely the fiber Jacobian
  equations on $K$.
\end{proof}

\begin{corollary}[Coupled formal-arc Smith reduction]\label{thm:coupled-smith}
  Under the hypotheses of Theorem~\ref{thm:coupled-jacobian}, put $R=\kk[[t]]$. Any formal arc
  $\gamma(t)=(x_1(t),x_2(t))$ in $X_Q$ with $x_1(0)=x_1$ is $G(R)$-equivalent to a fiber arc
  $(x_1,y(t))$. Its second differential is Smith-equivalent to
  \[
    I_{\rank d_{x_1}^2+\rank M(x_1,-)}\oplus d_{y(t)}^2|_{K\otimes R}\oplus0.
  \]
\end{corollary}
\begin{proof}
  By Proposition~\ref{prop:rigidity}, the first-component arc lies in the open orbit
  $G/G_{x_1}$. The smooth torsor $G\to G/G_{x_1}$ lifts it to $g(t)\in G(R)$ with
  $g(0)=1$, by successive infinitesimal lifts and completeness of $R$. Transport by
  $g(t)^{-1}$ preserves the Smith profile by equivariance and gives the fiber arc.
  Apply Theorem~\ref{thm:coupled-jacobian} by base change along this arc.
\end{proof}

\begin{corollary}\label{cor:coupled-linear}
  If $x_1\in X_{Q_1}(\kk)$ satisfies $H^2(C_{x_1}^\bullet)=0$ and $(x_1,x_2)\in X_Q(\kk)$,
  then along the linear fiber arc $\gamma(t)=(x_1,tx_2)$ every positive local Smith exponent
  of $d_\gamma^2$ equals $1$, with multiplicity
  $s_1(d_\gamma^2)=\rank_\kk(d_{x_2}^2|_{\ker M(x_1,-)})=\rank_\kk\beta_{(x_1,0)}([(0,x_2)],-)$.
\end{corollary}
\begin{proof}
  Homogeneity of $Q_2$ and bilinearity of $M$ give $\gamma\in X_Q(R)$. Applying
  Corollary~\ref{thm:coupled-smith} with $y(t)=tx_2$ and $d_{tx_2}^2=td_{x_2}^2$ shows that
  every positive local Smith exponent equals $1$ with multiplicity
  $\rank_\kk(d_{x_2}^2|_{\ker M(x_1,-)})$, which equals
  $\rank_\kk\beta_{(x_1,0)}([(0,x_2)],-)$ by Theorem~\ref{thm:smith-bridge}.
\end{proof}

\subsection{Coupled and fixed-component cohomology}

For arbitrary base laws, simultaneous first-order deformations of both
operations at $x=(x_1,x_2)\in X_Q(\kk)$ are coupled by the linearized compatibility operator
$L_x(\alpha,\beta)=M(x_1,\beta)+M(\alpha,x_2)\in\operatorname{Rel}_{12}(W)$
on the full operation space. Write $M_x=L_x|_{Z^2(C_{x_1}^\bullet)\oplus Z^2(C_{x_2}^\bullet)}$
for its restriction to separate cocycles.
Linearizing $Q(x_1+\varepsilon\alpha,x_2+\varepsilon\beta)=0$ gives the exact sequence
\begin{equation}\label{eq:coupled-mixexact}
  0\longrightarrow Z^2(C_x^\bullet)
  \longrightarrow Z^2(C_{x_1}^\bullet)\oplus Z^2(C_{x_2}^\bullet)
  \xrightarrow{M_x}\operatorname{Rel}_{12}(W),
\end{equation}
so $\dim T_x X_Q$ equals $\dim Z^2(C_{x_1}^\bullet)+\dim Z^2(C_{x_2}^\bullet)-\rank M_x$.
By Proposition~\ref{prop:Q-complex},
$M_x(d_{x_1}^1f,d_{x_2}^1f)=0$, so
$d_{\mathrm{mix}}^1(g):=M_x(d_{x_1}^1g,0)=-M_x(0,d_{x_2}^1g)$
maps $\mathfrak{gl}(W)$ into $\operatorname{im}M_x$ and satisfies
$M_x(d_{x_1}^1f_1,d_{x_2}^1f_2)=d_{\mathrm{mix}}^1(f_1-f_2)$.  Form the
two-term complexes in degrees one and two
\begin{align*}
  \widetilde C_x^\bullet&=[\mathfrak{gl}(W)\xrightarrow{d_x^1}Z^2(C_x^\bullet)],&
  \widetilde C_{x_1}^\bullet&=[\mathfrak{gl}(W)\xrightarrow{d_{x_1}^1}Z^2(C_{x_1}^\bullet)],\\
  \widetilde C_{x_2}^\bullet&=[\mathfrak{gl}(W)\xrightarrow{d_{x_2}^1}Z^2(C_{x_2}^\bullet)],&
  \widetilde C_{\mathrm{mix}}^\bullet&=[\mathfrak{gl}(W)\xrightarrow{d_{\mathrm{mix}}^1}\operatorname{im}M_x],
\end{align*}
with $\Psi_x^1(f_1,f_2)=f_1-f_2$ and
$\Psi_x^2(\alpha,\beta)=M_x(\alpha,\beta)$.

\begin{proposition}[Coupled Mayer--Vietoris sequence]\label{thm:cohomcomparison}
  At any $x=(x_1,x_2)\in X_Q(\kk)$, there is a short exact sequence of two-term complexes
  \begin{equation}\label{eq:mv-ses}
    0\longrightarrow\widetilde C_x^\bullet
    \longrightarrow\widetilde C_{x_1}^\bullet\oplus\widetilde C_{x_2}^\bullet
    \xrightarrow{\Psi_x^\bullet}\widetilde C_{\mathrm{mix}}^\bullet
    \longrightarrow0,
  \end{equation}
  inducing a Mayer--Vietoris exact sequence
  \begin{align}\label{eq:mixcohom}
    0&\longrightarrow\frg_x
       \xrightarrow{\iota}\frg_{x_1}\oplus\frg_{x_2}
       \xrightarrow{-}\ker d_{\mathrm{mix}}^1
       \xrightarrow{\partial}H^2(C_x^\bullet)\nonumber\\
     &\longrightarrow H^2(C_{x_1}^\bullet)\oplus H^2(C_{x_2}^\bullet)
       \xrightarrow{\operatorname{Obs}_x}\frac{\operatorname{Rel}_{12}(W)}{\operatorname{im}d_{\mathrm{mix}}^1}
       \longrightarrow\frac{\operatorname{Rel}_{12}(W)}{\operatorname{im}M_x}
       \longrightarrow0,
  \end{align}
  where $\iota(f)=(f,f)$, $\partial(g)=[(d_{x_1}^1g,0)]=[(0,-d_{x_2}^1g)]$, and the
  \emph{infinitesimal compatibility obstruction} $\operatorname{Obs}_x$ is induced by
  $M_x$.
\end{proposition}
\begin{proof}
  Exactness of \eqref{eq:mv-ses} follows from $\ker\Psi_x^1=\iota(\mathfrak{gl}(W))$ in
  degree one and \eqref{eq:coupled-mixexact} in degree two, while
  $M_x(d_{x_1}^1f_1,d_{x_2}^1f_2)=d_{\mathrm{mix}}^1(f_1-f_2)$ makes
  $\Psi_x^\bullet$ a cochain map. Since $\ker d_x^1=\frg_x$, $\ker d_{x_i}^1=\frg_{x_i}$,
  $H^1(\widetilde C_{\mathrm{mix}}^\bullet)=\ker d_{\mathrm{mix}}^1$, and
  $H^2(\widetilde C_{\mathrm{mix}}^\bullet)=(\operatorname{im}M_x)/\operatorname{im}d_{\mathrm{mix}}^1=\ker\bigl(\operatorname{Rel}_{12}(W)/\operatorname{im}d_{\mathrm{mix}}^1\to\operatorname{Rel}_{12}(W)/\operatorname{im}M_x\bigr)$,
  the cohomology sequence of \eqref{eq:mv-ses} yields \eqref{eq:mixcohom}, with
  $\partial(g)=[(d_{x_1}^1g,0)]=[(0,-d_{x_2}^1g)]$ via $g=\Psi_x^1(g,0)$.
\end{proof}

Restricting deformations to the fiber $\pi_1^{-1}(x_1)$ identifies the kernel of the first
projection $H^2(C_x^\bullet)\to H^2(C_{x_1}^\bullet)$ in \eqref{eq:mixcohom}: set
$Z^2_{\pi_1}(x)=Z^2(C_{x_2}^\bullet)\cap\ker M(x_1,-)$,
$B^2_{\pi_1}(x)=d_{x_2}^1(\frg_{x_1})$, and $H^2_{\pi_1}(x)=Z^2_{\pi_1}(x)/B^2_{\pi_1}(x)$.

\begin{proposition}[Fixed-component fiber cohomology]\label{prop:LP}
  At $x=(x_1,x_2)\in X_Q(\kk)$, one has $T_x(\pi_1^{-1}(x_1))=Z^2_{\pi_1}(x)$, the
  $G_{x_1}$-orbit in $\pi_1^{-1}(x_1)$ has tangent space $B^2_{\pi_1}(x)$, and there is an
  exact sequence
  \[
    0\longrightarrow H^2_{\pi_1}(x)
    \longrightarrow H^2(C_x^\bullet)
    \longrightarrow H^2(C_{x_1}^\bullet).
  \]
\end{proposition}
\begin{proof}
  Setting $\alpha=0$ in \eqref{eq:coupled-mixexact} gives
  $T_x(\pi_1^{-1}(x_1))=Z^2_{\pi_1}(x)$. Since $\operatorname{char}\kk=0$, $G_{x_1}$ is
  smooth \cite[Theorem~3.23]{Milne2017} with Lie algebra $\frg_{x_1}$, whose infinitesimal
  action on $x_2$ has image $B^2_{\pi_1}(x)$. Projecting $[(\alpha,\beta)]\mapsto[\alpha]$
  is well-defined because $f\in\mathfrak{gl}(W)$ acts diagonally; $(0,\beta)$ with
  $\beta\in Z^2_{\pi_1}(x)$ equals $d_x^1f$ if and only if $f\in\frg_{x_1}$ and
  $\beta=d_{x_2}^1f$, while $[\alpha]=0$ in $H^2(C_{x_1}^\bullet)$ allows subtracting
  $d_x^1f$ to reach $(0,\beta')$ with $\beta'\in Z^2_{\pi_1}(x)$.
\end{proof}

\section{Poisson algebras and Lie bialgebras as coupled quadratic schemes}\label{sec:coupled-examples}
\subsection{Poisson algebra laws}\label{subsec:poisson}

Specialize Section~\ref{sec:quadratic} to $\operatorname{Op}(W)=W^{2,1}$ and
$\operatorname{Rel}(W)=W^{3,1}$, with $G=\GL(W)$ acting by left transport of structure,
$(g\cdot\nu)(a,b)=g\nu(g^{-1}a,g^{-1}b)$, and define $Q_{\Pois}:W^{2,1}\to W^{3,1}$ by
\begin{align}\label{eq:MR}
  Q_{\Pois}(\nu)(a,b,c)={}&3\nu(\nu(a,b),c)-3\nu(a,\nu(b,c))
  -\nu(\nu(a,c),b)\nonumber\\
  &-\nu(\nu(b,c),a)+\nu(\nu(b,a),c)+\nu(\nu(c,a),b).
\end{align}
Put $\sPois(W)=X_{Q_{\Pois}}$; since scalars in $G$ act with weight $-1$, homogeneity gives
$\kk[\sPois(W)]^G=\kk$. Define polarization
$(\pi_+,\pi_-):W^{2,1}\xrightarrow{\sim}\Hom_\kk(\Sym^2W,W)\oplus\Hom_\kk(\Lambda^2W,W)$,
$\nu\mapsto(\mu,\eta)$, by
\begin{align}\label{eq:polar}
  \nu&=\mu+\eta,&
  \mu(a,b)&=\tfrac12\bigl(\nu(a,b)+\nu(b,a)\bigr),&
  \eta(a,b)&=\tfrac12\bigl(\nu(a,b)-\nu(b,a)\bigr).
\end{align}
Let $\sCom(W)\subseteq\mathbb A(\Hom_\kk(\Sym^2W,W))$ and
$\sLie(W)\subseteq\mathbb A(\Hom_\kk(\Lambda^2W,W))$ be the parameter schemes of commutative
associative and Lie laws, and let
$M_{\mathrm{Leib}}:\Hom_\kk(\Sym^2W,W)\times\Hom_\kk(\Lambda^2W,W)\to\Hom_\kk(\Sym^2W\otimes W,W)$
be the bilinear Leibniz map
$M_{\mathrm{Leib}}(\mu,\eta)(a,b,c)=\eta(\mu(a,b),c)-\mu(\eta(a,c),b)-\mu(a,\eta(b,c))$.

\begin{proposition}\label{prop:MR}
  The affine scheme $\sPois(W)$ represents Poisson algebra laws on $W$ with both operations
  allowed to vary. Under \eqref{eq:polar}, it is $G$-equivariantly isomorphic to the coupled
  quadratic subscheme of $\sCom(W)\times\sLie(W)$ cut out by $M_{\mathrm{Leib}}$.
\end{proposition}
\begin{proof}
  In \cite[Example~2, equation~(8)]{MarklRemm2006}, \eqref{eq:MR} generates the arity-three
  relation module of the Poisson operad, which under \eqref{eq:polar} is generated by the
  associative, Jacobi, and Leibniz relations. Because these relation subspaces coincide over
  $\kk$ under \eqref{eq:polar}, the corresponding polynomial ideals agree over any
  commutative $\kk$-algebra, and transport of structure commutes with \eqref{eq:polar}.
\end{proof}

Write $\pi_{\mathrm{com}}:\sPois(W)\to\sCom(W)$ and
$\pi_{\mathrm{lie}}:\sPois(W)\to\sLie(W)$ for the projections.

\begin{proposition}\label{prop:complex}
  For each $\nu\in\sPois(W)(\kk)$ with Poisson algebra $A_\nu$, $C_\nu^\bullet$ computes
  operadic Poisson cohomology in degree two:
  $H^2(C_\nu^\bullet)\cong H^2_{\Pois}(A_\nu,A_\nu)$.
\end{proposition}
\begin{proof}
  Operadic second deformation cohomology classifies Poisson laws over
  $\kk[\varepsilon]/(\varepsilon^2)$ reducing to $A_\nu$, modulo changes of basis
  reducing to the identity \cite[Theorem~12.2.10 and \S13.3]{LodayVallette2012},
  \cite[\S3.2 and \S5.2]{Remm2012}. By
  Proposition~\ref{prop:MR}, these laws are exactly $\nu+\varepsilon\varphi$ with
  $\varphi\in\ker d_\nu^2$. Transport by $1+\varepsilon f$ changes $\varphi$ by
  $-d_\nu^1f$. The resulting quotient is $H^2(C_\nu^\bullet)$.
\end{proof}

Instantiating Propositions~\ref{prop:coupled-fibers}, \ref{thm:cohomcomparison}, and
\ref{prop:LP} on $\sPois(W)\subseteq\sCom(W)\times\sLie(W)$ at $\nu=\mu+\eta$
with $A_\mu=(W,\mu)$ and $\frg=(W,\eta)$ yields the polarized fiber and cohomology structure
of $\sPois(W)$. Namely, $\pi_{\mathrm{com}}^{-1}(\mu)$ is the Jacobi zero scheme in the
space of skew biderivations
$\operatorname{Bider}(W,\mu):=\ker M_{\mathrm{Leib}}(\mu,-)\subseteq\Hom_\kk(\Lambda^2W,W)$
(identified via $da\wedge db\mapsto\eta(a,b)$ with
$\Hom_{A_\mu}(\Lambda^2_{A_\mu}\Omega^1_{A_\mu/\kk},A_\mu)$ when $A_\mu$ is unital
\cite{Huebschmann1990,LGPV2013}, and equal to $\Hom_\kk(\Lambda^2W,W)$ when $\mu=0$),
while $\pi_{\mathrm{lie}}^{-1}(\eta)$ is the associativity zero scheme in
$\Hom_\frg(\Sym^2W,W)$. The distributive-law operator \cite{FoxMarkl1997}
$L_\nu(\alpha,\beta)=M_{\mathrm{Leib}}(\mu,\beta)+M_{\mathrm{Leib}}(\alpha,\eta)$
into $\operatorname{Rel}_{\mathrm{Leib}}(W):=\Hom_\kk(\Sym^2W\otimes W,W)$, restricted to separate
cocycles as $M_\nu$, gives the exact sequence
\begin{align*}
  0&\longrightarrow\Der_{\Pois}(A_\nu)
  \xrightarrow{\iota}\Der(A_\mu)\oplus\Der(\frg)
  \xrightarrow{-}\ker d_{\mathrm{mix}}^1
  \xrightarrow{\partial}H^2_{\Pois}(A_\nu,A_\nu)\\
  &\longrightarrow H^2_{\Harr}(A_\mu,A_\mu)\oplus H^2_{\CE}(\frg,\frg)
  \xrightarrow{\operatorname{Obs}_\nu}\frac{\operatorname{Rel}_{\mathrm{Leib}}(W)}{\operatorname{im}d_{\mathrm{mix}}^1}
  \longrightarrow\frac{\operatorname{Rel}_{\mathrm{Leib}}(W)}{\operatorname{im}M_\nu}
  \longrightarrow0,
\end{align*}
and setting $H^2_{\LP}(A_\nu):=H^2_{\pi_{\mathrm{com}}}(\nu)$ defines skew-biderivation
Lichnerowicz--Poisson cohomology along $\pi_{\mathrm{com}}^{-1}(\mu)$ (even for nonunital
$A_\mu$) with exact sequence
\[
  0\longrightarrow H^2_{\LP}(A_\nu)
  \longrightarrow H^2_{\Pois}(A_\nu,A_\nu)
  \longrightarrow H^2_{\Harr}(A_\mu,A_\mu).
\]
By Proposition~\ref{prop:MR} and the minimal-relation invariance in Section~\ref{sec:quadratic},
$Q_{\Pois}$ and the coupled map $(\operatorname{Assoc},\operatorname{Jac},M_{\mathrm{Leib}})$
share identical $H^2(C_\nu^\bullet)$, $V(\kappa_\nu)$,
$\rank_\kk\beta_\nu([\varphi],-)$, and positive local Smith exponents of $d_\gamma^2$, with
$Q_{\Pois}(\varphi)=4\operatorname{Assoc}(\varphi)$ for symmetric $\varphi$ (see
\cite[\S\S3.3, 5.2]{Remm2012}).

\subsection{Lie bialgebra laws}\label{subsec:lieb}

Dualizing the second binary operation from an algebra multiplication to a coalgebra cobracket
yields the parameter scheme of Lie bialgebras \cite{Drinfeld1983,ChariPressley1994}, where
coupling is governed by a $1$-cocycle condition rather than a distributive law. Set
$\operatorname{Op}_1(W)=\Hom_\kk(\Lambda^2W,W)$,
$\operatorname{Op}_2(W)=\Hom_\kk(W,\Lambda^2W)$,
$\operatorname{Rel}_1(W)=\Hom_\kk(\Lambda^3W,W)$,
$\operatorname{Rel}_2(W)=\Hom_\kk(W,\Lambda^3W)$, and
$\operatorname{Rel}_{12}(W)=\Hom_\kk(\Lambda^2W,\Lambda^2W)$, with $G=\GL(W)$ acting by
transport of structure. Identifying $\Lambda^2W\subseteq W^{\otimes2}$ via
$u\wedge v=u\otimes v-v\otimes u$ and $\Lambda^3W\subseteq W^{\otimes3}$ as totally
skew-symmetric tensors, let $Q_1=\operatorname{Jac}$ cut out $\sLie(W)$, let
$Q_2=\operatorname{coJac}$ be the co-Jacobi map
$\operatorname{coJac}(\delta)=\operatorname{Cyc}_3((\delta\otimes\operatorname{id})\circ\delta)$
(where
$\operatorname{Cyc}_3(u\otimes v\otimes w)=u\otimes v\otimes w+v\otimes w\otimes u+w\otimes
u\otimes v$) cutting out the Lie coalgebra scheme $\sCoLie(W)$, and let
$M_{\mathrm{coc}}:\operatorname{Op}_1(W)\times\operatorname{Op}_2(W)\to\operatorname{Rel}_{12}(W)$
be Drinfeld's bilinear $1$-cocycle map
\[
  M_{\mathrm{coc}}(\eta,\delta)(a,b)
  =\delta(\eta(a,b))-a\cdot\delta(b)+b\cdot\delta(a),
\]
where $a\cdot(u\wedge v)=\eta(a,u)\wedge v+u\wedge\eta(a,v)$. Then
$\sLB(W)=X_Q\subseteq\sLie(W)\times\sCoLie(W)$ represents Lie bialgebra structures on $W$,
with $G$-equivariant projections $\pi_{\mathrm{lie}}:\sLB(W)\to\sLie(W)$ and
$\pi_{\mathrm{colie}}:\sLB(W)\to\sCoLie(W)$, and linear dualization
$(W,\eta,\delta)\mapsto(W^\vee,\delta^\vee,\eta^\vee)$ defines an isomorphism
$\sLB(W)\xrightarrow{\sim}\sLB(W^\vee)$ exchanging the two projections.

\begin{proposition}\label{prop:lieb-complex}
  For $x=(\eta,\delta)\in\sLB(W)(\kk)$ with Lie algebra $\frg=(W,\eta)$ and dual Lie
  algebra $\frg^*=(W^\vee,\delta^\vee)$, the tautological complex $C_x^\bullet$ computes
  the second Lie bialgebra deformation cohomology:
  $H^2(C_x^\bullet)\cong H^2_{\LB}(\frg,\delta)$.
\end{proposition}
\begin{proof}
  Equip the bi-reduced exterior space
  $\bigoplus_{p,q\ge1}\Lambda^p W^\vee\otimes\Lambda^q W\subseteq\Lambda(W^\vee\oplus W)$
  (with Lie degree $p+q-2$ and cohomological degree $p+q-1$) with the graded Lie big bracket
  induced by right-left contraction across the symmetric pairing between $W^\vee$ and $W$
  (see \cite{LecomteRoger1990}, \cite[\S1]{KosmannSchwarzbach1992}, and
  \cite[\S4]{KosmannSchwarzbach1996}).
  For $\Theta=\eta+\delta$ in Lie degree one, contracting one input with one output in
  $\{\eta,\eta\}$, $\{\eta,\delta\}$, and $\{\delta,\delta\}$ gives
  $2\operatorname{Jac}(\eta)$, $M_{\mathrm{coc}}(\eta,\delta)$, and
  $-2\operatorname{coJac}(\delta)$ in $\operatorname{Rel}_1(W)$, $\operatorname{Rel}_{12}(W)$,
  and $\operatorname{Rel}_2(W)$ respectively. Polarizing $\{\Theta,\Theta\}=0$ over
  $\kk[\varepsilon]/(\varepsilon^2)$ therefore rescales the three direct summands of
  $\operatorname{Rel}(W)$ by $(1,1,-1)$ on $\{\Theta,\alpha+\beta\}$, identifying the
  degree-two cocycles of $\{\Theta,-\}$ with $\ker d_x^2$. On degree-one cochains
  $f\in W^\vee\otimes W=\mathfrak{gl}(W)$, contraction gives
  $\{f,\Theta\}=(d_\eta^1f,d_\delta^1f)=d_x^1f$, so the coboundaries equal
  $\operatorname{im}d_x^1$ and the degree-two Lecomte--Roger cohomology is $H^2(C_x^\bullet)$.
\end{proof}

By Section~\ref{sec:coupled}, $\pi_{\mathrm{lie}}^{-1}(\eta)$ is
the co-Jacobi zero scheme inside $Z^1_{\CE}(\frg,\Lambda^2\frg)$, and dually
$\pi_{\mathrm{colie}}^{-1}(\delta)$ is the Jacobi zero scheme inside
$\ker M_{\mathrm{coc}}(-,\delta)$. With
$\Der_{\LB}(\frg,\delta)=\frg_x$ and
$\operatorname{CoDer}(W,\delta)=\ker d_\delta^1\cong\Der(\frg^*)$,
Proposition~\ref{thm:cohomcomparison} yields the exact sequence
\begin{align*}
  0&\longrightarrow\Der_{\LB}(\frg,\delta)
     \xrightarrow{\iota}\Der(\frg)\oplus\operatorname{CoDer}(W,\delta)
     \xrightarrow{-}\ker d_{\mathrm{mix}}^1
     \xrightarrow{\partial}H^2_{\LB}(\frg,\delta)\\
   &\longrightarrow H^2_{\CE}(\frg,\frg)\oplus H^2_{\CE}(\frg^*,\frg^*)
     \xrightarrow{\operatorname{Obs}_x}\frac{\operatorname{Rel}_{12}(W)}{\operatorname{im}d_{\mathrm{mix}}^1}
     \longrightarrow\frac{\operatorname{Rel}_{12}(W)}{\operatorname{im}M_x}
     \longrightarrow0,
\end{align*}
and Proposition~\ref{prop:LP} gives
$0\to H^2_{\pi_{\mathrm{lie}}}(x)\to H^2_{\LB}(\frg,\delta)\to
H^2_{\CE}(\frg,\frg)$.

\section{Rigid and semisimple laws}\label{sec:semisimple}
\subsection{Finite \'etale and semisimple Poisson laws}

When one component of a Poisson law is cohomologically rigid, Proposition~\ref{prop:orbit-bundle}
and Corollary~\ref{cor:orbit-thickening} reduce the open neighborhood of its orbit in
$\sPois(W)$ to a single linear-quadratic fiber problem. Along $\pi_{\mathrm{com}}$, finite
\'etale commutative algebras have no nonzero derivations or K\"ahler differentials, collapsing
the compatible bracket fiber to a reduced point.

\begin{proposition}\label{prop:etale}
  For any finite \'etale commutative $\kk$-algebra $A_\mu=(W,\mu)$, the zero-bracket Poisson
  law $\nu=(\mu,0)$ with Poisson algebra $A_\nu=(W,\mu,0)$ satisfies $H^2_{\Pois}(A_\nu,A_\nu)=0$, and
  $\mathscr O_\nu=\pi_{\mathrm{com}}^{-1}(\mathscr O_\mu)$ is an open smooth subscheme of
  $\sPois(W)$ of dimension $n^2$ whose closure is a generically reduced irreducible
  component.
\end{proposition}
\begin{proof}
  Because $A_\mu$ is separable over $\kk$, \cite[Theorem~9.2.11]{Weibel1994} gives
  $H^m_{\Hoch}(A_\mu,M)=0$ for all $m\ge1$ and all $A_\mu$-bimodules $M$. For $m=1$ and any
  symmetric $A_\mu$-bimodule $M$ (where inner derivations vanish), this gives
  $\Der_\kk(A_\mu,M)=0$, whence $\Omega^1_{A_\mu/\kk}=0$ and $\Der(A_\mu)=0$; for $m=2$,
  $Z^2_{\Harr}(A_\mu,A_\mu)\subseteq Z^2_{\Hoch}(A_\mu,A_\mu)$ and
  $B^2_{\Harr}(A_\mu,A_\mu)=B^2_{\Hoch}(A_\mu,A_\mu)$ give
  $H^2_{\Harr}(A_\mu,A_\mu)=0$. By Proposition~\ref{prop:rigidity}, $\mathscr O_\mu=G/G_\mu$
  is an open subscheme of $\sCom(W)$ of dimension $n^2$. For any commutative $\kk$-algebra
  $R_0$, $\Omega^1_{(A_\mu\otimes_\kk R_0)/R_0}\cong\Omega^1_{A_\mu/\kk}\otimes_\kk R_0=0$ forces
  $\operatorname{Bider}_{R_0}(W\otimes_\kk R_0,\mu\otimes\operatorname{id}_{R_0})=0$, so
  $\pi_{\mathrm{com}}^{-1}(\mu)=\Spec\kk$. Applying Corollary~\ref{cor:orbit-thickening} to
  $\pi_{\mathrm{com}}$ (with $d=1$) and Proposition~\ref{prop:rigidity} yields all claims.
\end{proof}

Turning to $\pi_{\mathrm{lie}}$, assume for the remainder of this section that $\kk$ is
algebraically closed, write $\mathfrak{sl}_m=\mathfrak{sl}_m(\kk)$, and let
$\frg=\bigoplus_{i=1}^s\frg_i$ ($s\ge1$) be a nonzero
semisimple Lie algebra of dimension $n$ on $W$ with fixed bracket $\eta$ and simple ideals
$\frg_i$.  Let
$I=\{i:\frg_i\cong\mathfrak{sl}_{m_i},m_i\ge3\}$, put $r=|I|$, and for $i\in I$ define
on $\frg_i$ (extending by zero on all other summands and mixed inputs)
\begin{equation}\label{eq:Jordan}
  \alpha_i(a,b)=ab+ba-\frac{2}{m_i}\operatorname{tr}(ab)1_{m_i}.
\end{equation}

\begin{lemma}\label{lem:rep}
  The space of symmetric $\frg$-equivariant products is
  $\Hom_\frg(\Sym^2\frg,\frg)=\bigoplus_{i\in I}\kk\alpha_i$.
\end{lemma}
\begin{proof}
  For $k\ne i$, $\frg_k$ acts trivially on $\Sym^2\frg_i$ and with $Z(\frg_k)=0$ on $\frg_k$,
  so $\Hom_\frg(\Sym^2\frg_i,\frg_k)=0$; for $i\ne j$, $\frg_i\otimes\frg_j$ is nontrivial on
  two simple ideals while each $\frg_k$ is nontrivial on one, so
  $\Hom_\frg(\frg_i\otimes\frg_j,\frg_k)=0$ by Schur's lemma. For a simple Lie algebra, the
  multiplicity of the adjoint module in its symmetric square is one in type $A_\ell$
  ($\ell\ge2$) and zero otherwise, by \cite[Theorem~3.3]{PanyushevYakimova2008} (see also
  \cite[Theorem~1.4]{LeFlochSmilga2024}). On $\mathfrak{sl}_{m_i}$ ($m_i\ge3$), this line is
  spanned by \eqref{eq:Jordan}.
\end{proof}

\begin{theorem}\label{thm:semisimple}
  For a fixed semisimple Lie bracket $\eta$ on $W$, the scheme of compatible commutative
  associative products is
  \begin{equation}\label{eq:semifiber}
    \pi_{\mathrm{lie}}^{-1}(\eta)\cong
    \Spec\frac{\kk[t_i\mid i\in I]}{(t_i^2\mid i\in I)}.
  \end{equation}
  It is a reduced point if and only if $\frg$ has no simple factor of type $A_\ell$ with
  $\ell\ge2$.
\end{theorem}
\begin{proof}
  By Section~\ref{subsec:poisson} and Lemma~\ref{lem:rep}, flatness over $\kk$ identifies
  the tautological $\frg$-equivariant symmetric product over any commutative $\kk$-algebra
  with $\mu=\sum_{i\in I}t_i\alpha_i$.  Writing
  $\operatorname{Assoc}(u)(a,b,c)=u(u(a,b),c)-u(a,u(b,c))$, direct-sum orthogonality gives
  $\operatorname{Assoc}(\mu)=\sum_{i\in I}t_i^2\operatorname{Assoc}(\alpha_i)$.  On diagonal traceless matrices in $\mathfrak{sl}_m$ ($m=m_i\ge3$), \eqref{eq:Jordan}
  satisfies
  \[
    \alpha_i(\alpha_i(a,b),c)-\alpha_i(a,\alpha_i(b,c))
    =\frac4m\bigl(\operatorname{tr}(bc)a-\operatorname{tr}(ab)c\bigr),
  \]
  which for $a=b=\operatorname{diag}(1,-1,0,\ldots,0)$ and
  $c=\operatorname{diag}(0,1,-1,0,\ldots,0)$ equals $\frac4m(-a-2c)\ne0$.  Since
  $\operatorname{Assoc}(\alpha_i)$ takes values in the direct summand $\frg_i$, the ideal
  generated by all associativity coordinates is $(t_i^2\mid i\in I)$.
\end{proof}

On reduced points Theorem~\ref{thm:semisimple} recovers Kubo's vanishing of compatible
associative products on $\frg$ \cite{Kubo1996}, whereas the nilpotent directions record
second-order obstructed products (in contrast to transposed Poisson structures on $\frg$,
where $\frac12$-derivations vanish already at first order
\cite{FerreiraKaygorodovLopatkin2021}).

\begin{corollary}\label{cor:semiH2}
  For the zero-multiplication Poisson law $\nu=(0,\eta)$ over semisimple $\frg=(W,\eta)$ with
  Poisson algebra $A_\nu=(W,0,\eta)$, one has $H^2_{\Pois}(A_\nu,A_\nu)\cong\kk^r$,
  $\dim T_\nu\sPois(W)=n^2-n+r$, and $V(\kappa_\nu)(\kk)=\{0\}$.
\end{corollary}
\begin{proof}
  By Whitehead's lemmas \cite[Corollaries~7.8.10 and 7.8.12]{Weibel1994},
  $\Der(\frg)=\operatorname{ad}(\frg)\cong\frg$ and $H^2_{\CE}(\frg,\frg)=0$.
  Propositions~\ref{prop:coupled-fibers} and \ref{prop:complex} with Lemma~\ref{lem:rep}
  therefore give $H^2_{\Pois}(A_\nu,A_\nu)\cong\Hom_\frg(\Sym^2\frg,\frg)\cong\kk^r$,
  $\dim T_\nu\sPois(W)=n^2-n+r$, and $\kappa_\nu$ induced by $\operatorname{Assoc}$ on
  $\bigoplus_{i\in I}\kk\alpha_i$. For $\varphi=\sum_{i\in I}c_i\alpha_i$ ($c_i\in\kk$),
  $\operatorname{Assoc}(\varphi)=\sum_{i\in I}c_i^2\operatorname{Assoc}(\alpha_i)=0$ forces
  all $c_i=0$ by Theorem~\ref{thm:semisimple}.
\end{proof}

By Theorem~\ref{thm:quadratic-rigidity}, Corollary~\ref{cor:semiH2} gives orbit openness and an upper bound $2^r$ on the generic length. Since $H^2_{\CE}(\frg,\frg)=0$ and
$\Der(\frg)\cong\frg$ make $\mathscr O_\eta=G/G_\eta$ an open subscheme of $\sLie(W)$ of
dimension $n^2-n$ ($G_\eta=\operatorname{Aut}(\frg)$) by Proposition~\ref{prop:rigidity},
Corollary~\ref{cor:orbit-thickening} upgrades this openness globally into an explicit
scheme-theoretic thickening.

\begin{theorem}\label{thm:orbitthickening}
  The preimage $\pi_{\mathrm{lie}}^{-1}(\mathscr O_\eta)$ is an open subscheme of
  $\sPois(W)$, $G$-equivariantly isomorphic to
  \[
    \pi_{\mathrm{lie}}^{-1}(\mathscr O_\eta)
    \cong G\mathbin{\times^{G_\eta}}\Spec\frac{\kk[t_i\mid i\in I]}{(t_i^2\mid i\in I)},
  \]
  whose closure in $\sPois(W)$ is an irreducible component of dimension $n^2-n$ and generic
  length $2^r$.
\end{theorem}
\begin{proof}
  By Theorem~\ref{thm:semisimple}, $\pi_{\mathrm{lie}}^{-1}(\eta)$ is the finite local
  $\kk$-scheme \eqref{eq:semifiber} of dimension $2^r$, on which $G_\eta$ fixes
  $\nu=(0,\eta)$. Apply Proposition~\ref{prop:orbit-bundle} and
  Corollary~\ref{cor:orbit-thickening} to $\pi_{\mathrm{lie}}:\sPois(W)\to\sLie(W)$.
\end{proof}

In particular, the open preimage $\pi_{\mathrm{lie}}^{-1}(\mathscr O_\eta)$ has underlying
reduced scheme $G/G_\eta$, whereas its closure in $\sPois(W)$ (whose reduced scheme is the
orbit closure $\overline{G\cdot\nu}_{\mathrm{red}}$, strictly containing $(0,0)$ via
scalar homotheties $t\nu\to0$) is generically nonreduced if and only if $r>0$.

\begin{corollary}\label{cor:formal-local}
  The open subscheme $\pi_{\mathrm{lie}}^{-1}(\mathscr O_\eta)\subseteq\sPois(W)$ is locally
  a Gorenstein complete intersection whose nilradical $\mathcal N$ satisfies
  $\mathcal N^{r+1}=0$ and $\mathcal N^r\ne0$ (with $\mathcal N^0=\cO$). At every
  point $x\in G\cdot\nu(\kk)$, its completed local ring is isomorphic
  to
  \begin{equation}\label{eq:formal-local}
    \widehat{\cO}_{\sPois(W),x}
    \cong\frac{\kk[[z_1,\ldots,z_{n^2-n},t_1,\ldots,t_r]]}{(t_1^2,\ldots,t_r^2)},
  \end{equation}
  and the transverse local ring of Lemma~\ref{lem:transverse-cone} has Hilbert series
  $(1+z)^r$, attaining equality in Theorem~\ref{thm:quadratic-rigidity} and
  Corollary~\ref{cor:rigidity-equality}.
\end{corollary}
\begin{proof}
  The smooth $G_\eta$-torsor $G\to G/G_\eta=\mathscr O_\eta$ admits \'etale-local
  sections, and $\mathscr O_\eta$ is smooth of dimension $n^2-n$.
  By Theorem~\ref{thm:orbitthickening}, the open preimage $\pi_{\mathrm{lie}}^{-1}(\mathscr O_\eta)$
  is therefore \'etale-locally a product with the fiber
  $\Spec(\kk[t_1,\ldots,t_r]/(t_1^2,\ldots,t_r^2))$.
  The maximal ideal $(t_1,\ldots,t_r)$ of this Artinian complete intersection has
  nilpotency index $r+1$. Its extension to the product is the nilradical.
  The nilradical and its powers descend along the faithfully flat \'etale charts. Completing at $x$ yields \eqref{eq:formal-local}. The fixed-bracket directions
  $\Hom_\kk(\Sym^2W,W)$ together with a complement to the Lie orbit tangent define a
  transverse affine slice as in Lemma~\ref{lem:transverse-cone}; the Lie slice is a
  reduced point locally by cohomological rigidity. Hence its transverse local ring
  is the computed Poisson fiber, with Hilbert series $(1+z)^r$. The generic-length
  and degreewise bounds of Theorem~\ref{thm:quadratic-rigidity} are all attained,
  giving the equality case of Corollary~\ref{cor:rigidity-equality}.
\end{proof}

Already for $\frg=\mathfrak{sl}_3$, $\pi_{\mathrm{lie}}^{-1}(\eta)\cong\Spec\kk[t]/(t^2)$,
$H^2_{\Pois}(A_\nu,A_\nu)\cong\kk$, and
$\widehat{\cO}_{\sPois(\kk^8),\nu}\cong\kk[[z_1,\ldots,z_{56},t]]/(t^2)$, giving a
$56$-dimensional generically nonreduced component of $\sPois(\kk^8)$ of generic length two
(compare \cite{Mumford1962,Richardson1967,GerstenhaberSchack1986}). The ring $R=\kk[[t]]$ is reduced, and $G\cdot\nu$ is open in $|\sPois(W)|$.
Every formal arc $\gamma:\Spec R\to\sPois(W)$ through $\nu$ therefore factors
through $G/G_\eta$. Equivariance rules out positive Smith exponents for both
$d_\gamma^1$ and $d_\gamma^2$. Thus $\kappa_\nu$ and \eqref{eq:formal-local}
capture nilpotent deformation structure invisible to Smith profiles along reduced formal arcs.

\subsection{Semisimple Lie bialgebras and the modified classical Yang--Baxter bundle}

Continuing over the algebraically closed field $\kk$, over the exact same open semisimple Lie
orbit $\mathscr O_\eta=G/G_\eta\subseteq\sLie(W)$ the preimage in $\sLB(W)$ exhibits the
opposite behavior: instead of an anisotropic finite thickening, the fiber is a
positive-dimensional quadratic cone. For $r\in\Lambda^2\frg$,
write $\delta_r(a)=a\cdot r$ for the coboundary $1$-cocycle and
$[r,r]=[r_{12},r_{13}]+[r_{12},r_{23}]+[r_{13},r_{23}]\in\Lambda^3\frg$ for the classical
Yang--Baxter bracket with symmetric polarization
$\langle r,s\rangle=\tfrac12([r+s,r+s]-[r,r]-[s,s])\in\Lambda^3\frg$, and define the
modified classical Yang--Baxter scheme $\smCYBE(\frg)\subseteq\mathbb A(\Lambda^2\frg)$
as the zero scheme of the homogeneous quadratic map
\begin{equation}\label{eq:mcybe}
  r\longmapsto[r,r]\bmod(\Lambda^3\frg)^\frg\in\Lambda^3\frg/(\Lambda^3\frg)^\frg.
\end{equation}

\begin{theorem}\label{thm:lieb-semisimple}
  For a semisimple Lie algebra $\frg=(W,\eta)$, the coboundary map $r\mapsto\delta_r$
  identifies $\pi_{\mathrm{lie}}^{-1}(\eta)\cong\smCYBE(\frg)$ in $\sLB(W)$,
  and $\pi_{\mathrm{lie}}^{-1}(\mathscr O_\eta)$ is an open subscheme of $\sLB(W)$
  $G$-equivariantly isomorphic to $G\mathbin{\times^{G_\eta}}\smCYBE(\frg)$.
\end{theorem}
\begin{proof}
  By Whitehead's first lemma \cite[Corollary~7.8.10]{Weibel1994},
  $H^1_{\CE}(\frg,\Lambda^2\frg)=0$, so every $1$-cocycle in $Z^1_{\CE}(\frg,\Lambda^2\frg)$
  is a coboundary $\delta_r$ ($r\in\Lambda^2\frg$). Because the ideals $\frg_i$ are pairwise
  non-isomorphic simple $\frg$-modules, Schur's lemma gives
  $\Hom_\frg(\frg,\frg)=\bigoplus_{i=1}^s\kk\operatorname{id}_{\frg_i}$; identifying
  $\frg\cong\frg^\vee$ via the nondegenerate Killing form makes each
  $\operatorname{id}_{\frg_i}$ symmetric, whence
  $(\Lambda^2\frg)^\frg\cong\Hom_\frg(\frg,\frg)_{\mathrm{skew}}=0$ and
  $\Lambda^2\frg\xrightarrow{\sim}Z^1_{\CE}(\frg,\Lambda^2\frg)$ (remaining an isomorphism
  after any base change $\kk\to R_0$). By Drinfeld's identity
  $\operatorname{coJac}(\delta_r)(a)=-a\cdot[r,r]$
  (\cite{Drinfeld1983}; see \cite[Proposition~2.1.2]{ChariPressley1994}), $r\mapsto\operatorname{coJac}(\delta_r)$
  factors as \eqref{eq:mcybe} followed by the split $\kk$-linear injection
  $\Lambda^3\frg/(\Lambda^3\frg)^\frg\hookrightarrow\Hom_\kk(\frg,\Lambda^3\frg)$,
  $[\omega]\mapsto(a\mapsto-a\cdot\omega)$, which remains injective over any commutative $\kk$-algebra
  $R_0$; thus $\pi_{\mathrm{lie}}^{-1}(\eta)\cong\smCYBE(\frg)$ as schemes. Apply
  Proposition~\ref{prop:orbit-bundle} to $\pi_{\mathrm{lie}}:\sLB(W)\to\sLie(W)$.
\end{proof}

By Proposition~\ref{prop:coupled-fibers}, at $x=(\eta,0)$ one has
$H^2_{\LB}(\frg,0)\cong\Lambda^2\frg$, and $\kappa_x$ and $\beta_x$ factor through
the effective target $\Lambda^3\frg/(\Lambda^3\frg)^\frg$ via the injection
$[\omega]\mapsto(a\mapsto-a\cdot\omega)$ into
$\Hom_\kk(\frg,\Lambda^3\frg)\subseteq\operatorname{coker}d_x^2$ applied to $[r,r]$ and
$\langle r,s\rangle$. Since $s\ge1$, choosing a root
vector $e$ for a Cartan element $h$ with $[h,e]=2e$ gives a nonzero triangular element
$r=h\wedge e\in\smCYBE(\frg)(\kk)$ (as $[r,r]\in\Lambda^3(\kk h\oplus\kk
e)=0$). Along the linear arc $\gamma_r(t)=(\eta,t\delta_r)$ in $\sLB(W)$, injectivity of
$r\mapsto\delta_r$ gives $t\delta_r\ne0$ for $t\ne0$, whereas every point of
$G\cdot(\eta,0)$ has zero cobracket; thus $(\eta,0)$ is never geometrically rigid in
$\sLB(W)$ (contrasting with Theorem~\ref{thm:orbitthickening} in $\sPois(\kk^8)$).

Because $H^2_{\CE}(\frg,\frg)=0$, Corollary~\ref{thm:coupled-smith} and Theorem~\ref{thm:lieb-semisimple} gauge-transform any formal arc $\gamma(t)=(\eta(t),\delta(t))$ in
$\sLB(W)(R)$ with $\eta(0)=\eta$ to a fiber arc $(\eta,\delta_{r(t)})$
($r(t)\in\smCYBE(\frg)(R)$); since
$d_{\delta_{r(t)}}^2(\delta_s)(a)=-2a\cdot\langle r(t),s\rangle$ factors through the split
injection
$(\Lambda^3\frg/(\Lambda^3\frg)^\frg)\otimes R\hookrightarrow\Hom_R(\frg\otimes R,\Lambda^3\frg\otimes R)$,
the positive local Smith exponents of $d_\gamma^2$ coincide with those of the Jacobian
$s\mapsto 2\langle r(t),s\rangle\bmod(\Lambda^3\frg)^\frg\otimes R$ of \eqref{eq:mcybe}
along $r(t)$.

\begin{corollary}\label{thm:lieb-smith}
  For semisimple $\frg=(W,\eta)$ and $r\in\smCYBE(\frg)(\kk)$, along the linear
  coboundary arc $\gamma_r(t)=(\eta,t\delta_r)$ every positive local Smith exponent of
  $d_{\gamma_r}^2$ equals $1$, with multiplicity
  \[
    s_1(d_{\gamma_r}^2)
    =\rank_\kk\bigl(s\longmapsto\langle r,s\rangle\bmod(\Lambda^3\frg)^\frg\bigr),
  \]
  and $\sInc_{\sLB}|_{\gamma_r}$ is flat over $\kk[[t]]$ if and only if
  $\langle r,\Lambda^2\frg\rangle\subseteq(\Lambda^3\frg)^\frg$.
\end{corollary}
\begin{proof}
  Apply Corollary~\ref{cor:coupled-linear} and Proposition~\ref{prop:inc-arc} at
  $(\eta,\delta_r)$, using $d_{\delta_r}^2(\delta_s)(a)=-2a\cdot\langle r,s\rangle$ and
  injectivity of $\Lambda^3\frg/(\Lambda^3\frg)^\frg\hookrightarrow\Hom_\kk(\frg,\Lambda^3\frg)$.
\end{proof}

In rank one, every $3$-vector is $\frg$-invariant, so the modified classical Yang--Baxter
relation vanishes identically and nonrigidity along coboundary rays is witnessed only by
$d^1$.

\begin{corollary}\label{cor:lieb-sl2}
  For $\frg=\mathfrak{sl}_2$,
  $\pi_{\mathrm{lie}}^{-1}(\mathscr O_\eta)\cong G\mathbin{\times^{G_\eta}}\mathbb A^3_\kk$
  is a smooth $9$-dimensional open subscheme of $\sLB(\kk^3)$, and along the linear arc
  $\gamma_r(t)=(\eta,t\delta_r)$ of any nonzero $r\in\Lambda^2\mathfrak{sl}_2$ the incidence
  pullback $\sInc_{\sLB}|_{\gamma_r}$ is flat over $\kk[[t]]$ while $d_{\gamma_r}^1$ has
  positive local Smith exponents $1,1$.
\end{corollary}
\begin{proof}
  Since $\dim\Lambda^3\mathfrak{sl}_2=1$ and
  $\mathfrak{sl}_2=[\mathfrak{sl}_2,\mathfrak{sl}_2]$ acts trivially on
  $\Lambda^3\mathfrak{sl}_2$, we have
  $(\Lambda^3\mathfrak{sl}_2)^{\mathfrak{sl}_2}=\Lambda^3\mathfrak{sl}_2$; thus
  $\smCYBE(\mathfrak{sl}_2)=\mathbb A(\Lambda^2\mathfrak{sl}_2)$,
  $\dim\pi_{\mathrm{lie}}^{-1}(\mathscr O_\eta)=6+3=9$, and $\sInc_{\sLB}|_{\gamma_r}$ is
  flat over $\kk[[t]]$ with $s_1(d_{\gamma_r}^2)=0$ by Theorem~\ref{thm:lieb-semisimple}
  and Corollary~\ref{thm:lieb-smith}. Meanwhile, $d_{\gamma_r}^1=(d_\eta^1,td_{\delta_r}^1)$ has
  $t$-independent first block $d_\eta^1$ of rank $6$ with
  $\ker d_\eta^1=\Der(\mathfrak{sl}_2)\cong\mathfrak{sl}_2$; row-clearing complementary
  columns puts $d_{\gamma_r}^1$ into Smith-equivalent form
  $I_6\oplus t(d_{\delta_r}^1|_{\Der(\mathfrak{sl}_2)})$. Since
  $\ker(d_{\delta_r}^1|_{\Der(\mathfrak{sl}_2)})=\{\operatorname{ad}_a:a\cdot r=0\}$ has
  dimension $1$ (as $\Lambda^2\mathfrak{sl}_2\cong\mathfrak{sl}_2$ and every nonzero element
  of $\mathfrak{sl}_2$ has $1$-dimensional centralizer),
  $d_{\delta_r}^1|_{\Der(\mathfrak{sl}_2)}$ has $\kk$-rank $3-1=2$, giving positive local
  Smith exponents $1,1$.
\end{proof}

In rank at least two, already abelian Cartan $r$-matrices produce non-flat incidence
pullbacks with a uniform root-theoretic $d^2$-torsion multiplicity.

\begin{corollary}\label{cor:lieb-cartan}
  Let $\frg=(W,\eta)$ be semisimple with Cartan subalgebra $\mathfrak h$ of rank $\ell\ge2$ and root
  system $\Phi$. For any $2$-plane $\kk h_1\oplus\kk h_2\subseteq\mathfrak h$ on which no
  form in $\Phi\cup((\Phi+\Phi)\setminus\{0\})$ vanishes, the Cartan element
  $r=h_1\wedge h_2\in\smCYBE(\frg)(\kk)$ gives a linear arc $\gamma_r$ along
  which $\sInc_{\sLB}|_{\gamma_r}$ is non-flat over $\kk[[t]]$ and $d_{\gamma_r}^2$ has
  positive local Smith exponents $1$ with multiplicity
  \[
    s_1(d_{\gamma_r}^2)=\frac{|\Phi|(|\Phi|+2\ell-4)}{2}>0.
  \]
  Moreover, $\dim H^2_{\LB}(\frg,\delta_r)=\binom\ell2+|\Phi|/2$.
\end{corollary}
\begin{proof}
  By hypothesis $v_\lambda:=\lambda(h_1)h_2-\lambda(h_2)h_1\ne0$ for every
  $\lambda\in\Phi\cup((\Phi+\Phi)\setminus\{0\})$ (such $2$-planes form a dense open family,
  and equal $\mathfrak h$ itself when $\ell=2$). Since $\mathfrak h$ is abelian, $[r,r]=0$. Writing
  $\frg=\mathfrak h\oplus\bigoplus_{\alpha\in\Phi}\kk e_\alpha$, one computes
  $\langle r,\Lambda^2\mathfrak h\rangle=0$,
  $\langle r,h\wedge e_\alpha\rangle=\tfrac12 h\wedge v_\alpha\wedge e_\alpha\in\Lambda^2\mathfrak h\wedge\kk e_\alpha$
  (spanning an $(\ell-1)$-dimensional space for each $\alpha\in\Phi$),
  $\langle r,e_\alpha\wedge e_{-\alpha}\rangle=0$, and
  $\langle r,e_\alpha\wedge e_\beta\rangle=-\tfrac12 v_{\alpha+\beta}\wedge e_\alpha\wedge e_\beta\ne0$
  in $\mathfrak h\wedge\kk e_\alpha\wedge\kk e_\beta$ for each of the
  $\tfrac12|\Phi|(|\Phi|-2)$ unordered pairs with $\alpha+\beta\ne0$. Because all these
  summands are direct and carry nonzero $\mathfrak h$-weights while
  $(\Lambda^3\frg)^\frg\subseteq(\Lambda^3\frg)_0$ has weight zero,
  $\operatorname{im}\langle r,-\rangle\cap(\Lambda^3\frg)^\frg=\{0\}$, giving rank
  $|\Phi|(\ell-1)+\tfrac12|\Phi|(|\Phi|-2)=\tfrac12|\Phi|(|\Phi|+2\ell-4)$; apply
  Corollary~\ref{thm:lieb-smith}.

  The same root-space calculation gives
  $\dim T_r\smCYBE(\frg)=\binom\ell2+3|\Phi|/2$. The infinitesimal
  stabilizer of $r$ in $\frg$ is $\mathfrak h$: each root vector acts nontrivially
  on $r$, and the resulting vectors belong to distinct root spaces of
  $\Lambda^2\frg$. Since all derivations of $\frg$ are inner, the fixed-bracket
  cohomology is the quotient of this tangent space by an orbit tangent of dimension
  $|\Phi|$. Proposition~\ref{prop:LP} and Whitehead's second lemma therefore give
  $\dim H^2_{\LB}(\frg,\delta_r)=\binom\ell2+|\Phi|/2$.
\end{proof}

In particular, for $\frg=\mathfrak{sl}_3$ ($\ell=2$, $|\Phi|=6$), every nonzero
$r\in\Lambda^2\mathfrak h$ yields $s_1(d_{\gamma_r}^2)=18$ independent degree-one $t$-torsion generators in
$\sInc_{\sLB}|_{\gamma_r}$.

\subsection*{Acknowledgements}
Large language models were used during the preparation of this manuscript to assist with
drafting and refactoring the exposition, checking bibliographic metadata, and performing
adversarial verification passes on the arguments and calculations. All mathematical results,
proofs, and claims were verified by the author, who takes full responsibility for the
content of the paper.

\bibliographystyle{amsalpha}
\bibliography{references}
\end{document}